\documentclass[11pt]{article}
\usepackage[utf8]{inputenc}
\usepackage[T1]{fontenc}
\usepackage{lmodern}
\usepackage[a4paper,margin=1in]{geometry}
\usepackage{amsmath,amssymb,amsthm,mathtools,bm}
\usepackage{graphicx,booktabs,array,enumitem}
\usepackage[dvipsnames]{xcolor}
\usepackage[round,authoryear]{natbib}
\usepackage[colorlinks=true,linkcolor=blue!50!black,citecolor=blue!50!black,urlcolor=blue!50!black]{hyperref}
\usepackage[nameinlink,capitalise]{cleveref}
\usepackage{setspace}
\setlist{itemsep=2pt,topsep=4pt}
\newtheorem{theorem}{Theorem}
\newtheorem{proposition}{Proposition}
\newtheorem{lemma}{Lemma}
\newtheorem{corollary}{Corollary}
\newtheorem{conjecture}{Conjecture}
\crefname{conjecture}{Conjecture}{Conjectures}
\Crefname{conjecture}{Conjecture}{Conjectures}
\theoremstyle{definition}
\newtheorem{definition}{Definition}

\theoremstyle{remark}
\newtheorem{remark}{Remark}
\crefname{assumption}{Assumption}{Assumptions}

\newcommand{\R}{\mathbb{R}}
\newcommand{\E}{\mathbb{E}}

\newcommand{\one}{\mathbf{1}}
\newcommand{\diag}{\operatorname{diag}}
\newcommand{\Gh}{\hat G}

\newcommand{\Zs}{\mathcal{Z}}

\newcommand{\simplex}{\Delta}

\newcommand{\T}{\mathcal{T}}

\title{Territories of Competing Cascades\\ above the Epidemic Threshold}
\author{Anirban Karmakar\thanks{3SC Solutions. ORCID: 0009-0003-0332-9696. Email: \href{mailto:anirban.karmakar82@gmail.com}{anirban.karmakar82@gmail.com}.}}
\date{December 2026}
\begin{document}
\maketitle
\begin{abstract}
\noindent Two parties seed rival messages that spread as competing independent cascades on a sparse stochastic block model. Above the epidemic threshold the resulting seeding game is, to first order, a lottery contest for the giant component in which a seed's weight is the Perron vector of the offspring matrix. We characterise seed territories beyond this first order. When every other eigenvalue lies inside the unit disc, territories are the lottery share plus an explicit periphery term. In general each eigenvalue outside the unit disc adds a correction of predictable order, so the error of the lottery approximation is at most $O(\varepsilon)$, $O(\varepsilon\log(1/\varepsilon))$ or $O(\varepsilon^{1-\alpha})$ in the seed density. The coefficient of the correction is log-periodic in the growth-weighted seeding for a positive eigenvalue and log-anti-periodic for an eigenvalue below $-1$, so that in the latter case the correction changes sign within every factor $\rho$ of seeding. When the second eigenvalue exceeds 1 the contest is tilted toward slower-growing communities; we prove this for two communities, and for more under order conditions. With no cross links the game splits into separate contests, a lottery Blotto game. A representation of territories by random protection sets extends them analytically to complex and slightly negative densities; a normal-families argument then shows that, for small budgets and at every allocation, the exact game's first and second derivatives converge to the lottery's. Seeding the fastest-growing community is then strictly dominant for both parties, and with two communities the payoffs have the favourite/underdog curvature of the lottery. When growth weights tie, the tilt decides which of the tied communities both parties seed, but only with three or more communities: with two, a tie removes the tilt. Near a tie, the target switches from the tilt's choice to the lottery's as the budget falls. At moderate budgets an exact decomposition splits each party's payoff into a growth-weighted share of total reach plus a zero-sum transfer; the share term explains why, in our computations, the larger party is the favourite and diversifies toward the planner's target, while the transfer, small in levels, carries much of the marginal incentive. Village networks from India illustrate the regime in which the second eigenvalue exceeds 1 and, with two caste blocs, each bloc is viral on its own.


\end{abstract}

\section{Introduction}\label{sec:intro}

Two parties seed rival messages in a society divided into communities, and the messages spread as competing independent cascades on a sparse stochastic block model (SBM). In a companion paper \citep{KR_companion_A} we show that a party's expected reach is its number of seeds in each community times the expected \emph{territory} of a seed there, derive an exact large-network formula for territories, and study the resulting multi-market Cournot game. Above the epidemic threshold the game is, to first order, a lottery contest for the giant component: a seed in community $k$ holds the share $\psi_k/\psi^\top N$ of it, where $\psi$ is the Perron vector of the offspring matrix and $N$ the seed allocation.

This paper studies territories above the threshold beyond first order, and what the corrections do to the game. Our results are as follows.

\begin{enumerate}[leftmargin=*]
\item \textbf{Next-order territories} (\cref{prop:Vnext}). When every non-Perron eigenvalue of the offspring matrix lies inside the unit disc, each territory is the lottery share of the giant plus an explicit periphery term, with an absolute error $o(1)$, that is, a relative error $o(\varepsilon)$ in the total seed density $\varepsilon$.
\item \textbf{The tilted lottery} (\cref{prop:tilt}). When the second eigenvalue exceeds 1, the contest's weights are tilted along the second eigenvector. With two communities, $\lambda_2>1$ forces each community to be viral on its own. With two communities the tilt favours the slower-growing community (\cref{thm:tiltsign}); with more, it does so under order conditions on the network (\cref{thm:tiltsignK}), and we conjecture that monotonicity of $\varphi/\psi$ suffices (\cref{conj:tilt}). With no cross links, the game becomes one Tullock contest per community, and the equilibrium is a lottery Blotto allocation (\cref{lem:sep,prop:blotto}); how the two limits connect as cross links weaken is open.
\item \textbf{A spectral expansion for every spectrum} (\cref{thm:spectral}). Each eigenvalue outside the unit disc adds a term of relative order $(\psi^\top N)^{1-\alpha_i}$, $\alpha_i=\log|\lambda_i|/\log\rho$, with a log-periodic coefficient. The error of the lottery approximation is therefore at most $O(\varepsilon)$, $O(\varepsilon\log(1/\varepsilon))$ or $O(\varepsilon^{1-\alpha^*})$ as the second-largest eigenvalue in modulus is below, at or above~1. For an eigenvalue below $-1$, which arises in disassortative networks, the coefficient is log-anti-periodic: the correction changes sign within every factor $\rho$ of growth-weighted seeding, at the zeros of the coefficient.
\item \textbf{The exact game with small budgets} (\cref{thm:smallC2,thm:smallC2b,cor:smallexact,cor:dominant}). Territories have a representation as expected numbers of vertices whose random ``protection sets'' contain no seed (\cref{lem:protect}). It extends territories analytically to complex and slightly negative seed densities (\cref{lem:negdens}), and a normal-families argument then shows that the first and second derivatives of the exact territories converge to those of the lottery, at every seed allocation including those that leave communities unseeded. The first-derivative limits make seeding the fastest-growing community strictly dominant for both parties, for any number of communities, so the small-budget game has a unique equilibrium. The second-derivative limits show that, with two communities, the favourite in the race for the giant sees strategic complements and the underdog strategic substitutes in the exact game; at small budgets this describes the shape of the payoffs rather than behaviour, since best responses do not move.
\item \textbf{Ties in growth weights} (\cref{lem:tiltpay,lem:equitable,thm:tied,prop:unif,thm:neartie}). To next order the payoff is a lottery plus a zero-sum transfer of order $T^{1-\alpha}$ driven by the tilt. When the maximum of $\psi$ is attained in several communities, the transfer decides which one both parties seed; with a negative second eigenvalue the target alternates as the budget is multiplied by $\rho$, although in our example only at budgets far below those we can compute. The expansions are uniform over nearby networks, and this gives a near-tie result: when the lottery favours one community by a small gap $\gamma$ and the tilt favours another, the target switches from the tilt's choice to the lottery's as the budget falls below a level of order $\gamma^{1/(1-\alpha)}$. With two communities a tie removes the tilt entirely, and more generally the tilt cannot separate communities merged by an equitable partition, so it decides ties only with three or more communities.
\item \textbf{Moderate budgets} (\cref{sec:moderate}). An exact identity writes each party's payoff as its growth-weighted share of total reach plus a zero-sum transfer (\cref{lem:Vsplit}). Keeping only the share gives a ``common-pot'' contest in which the larger party is the favourite and the smaller party seeds faster-growing communities (\cref{prop:Vunequal}). In the exact game, computed on 480 cases, the larger party is the favourite and sees strategic complements at equilibrium while the smaller party sees substitutes. The transfer is negligible in payoffs but carries much of the marginal incentive, so the common pot explains the direction of these findings but is not a quantitative approximation.
\item \textbf{Convexity of territories.} Territory convexity, the one ingredient missing for these conclusions at moderate budgets, is equivalent to the positivity of a weighted count of pairs in protection sets (\cref{lem:TCpair}); we state it as \cref{conj:TC} and report the evidence.
\item \textbf{Village networks} (\cref{sec:villages}). In 69 Indian village networks split into two caste blocs, $\lambda_2>1$, and so each bloc is viral on its own, in most villages at moderate transmission probabilities, and the exact equilibrium is close to that of separate contests for each bloc.
\end{enumerate}

\paragraph{Related work.} Competing first-passage percolation and competing epidemics describe how a giant component is split between rival infections \citep{Antunovi__2016,Deijfen_2016,Ahlberg_2019,Karrer_2011}. Our setting differs in having many seeds placed by block, a multi-type Poisson limit, and a tie rule; the questions are about the dependence of each seed's share on the allocation, which is what a game needs. Competitive seeding and competitive diffusion games on networks are studied by \citet{Bharathi,Alon_2010,Goyal_2019,Bimpikis_2016,Fazeli_2017}, among others; \citet{Bimpikis_2016} in particular study how competing firms target advertising across a network. These works do not analyse seed territories above the epidemic threshold. The total reach solves the final-size equation of multitype epidemics \citep{Ball_1993}. The tools are the inhomogeneous random graphs of \citet{Bollob_s_2007}, multi-type branching processes \citep{Kesten_1966,Athreya_1969}, and, for the small-budget analysis, analytic continuation and normal families. For the fluctuations of multitype branching processes and generalised P\'olya urns, non-Perron eigenvalues produce a small/critical/large trichotomy according as their real part is below, at or above half the Perron root in continuous time \citep{Athreya_1969,Janson_2004}, which corresponds to $|\lambda_i|^2=\rho$ for discrete generations. Our spectral expansion has a trichotomy of the same shape at $|\lambda_i|=1$, because territories are expectations: the comparison is between $\lambda_i^t$ and the bounded periphery contributions, not with fluctuations of order $\rho^{t/2}$. The log-periodic coefficients are of the kind familiar from discrete-generation asymptotics, which Mellin-transform methods analyse through their Fourier coefficients \citep{Flajolet_1995}.

\paragraph{Organisation.} \Cref{sec:prelim} recalls the model and the first-order results. \Cref{sec:viral} gives the next-order and spectral expansions and the tilt; \cref{sec:lam2} treats convexity and the exact game with small budgets, and \cref{sec:moderate} the exact game at moderate budgets. \Cref{sec:villages} reports the village evidence and \cref{sec:conclusion} concludes.

\section{Model and results from the companion paper}\label{sec:prelim}

We use the model, notation and territory formula of \citet{KR_companion_A}, recalled here. Proofs of the results in this section are in that paper, except for \cref{lem:protect,lem:TCpair}, whose proofs we repeat because the arguments below build on them.

\subsection{Society and network}\label{sec:model}
A society has $n$ people divided into $K\ge 1$ communities; community $k$ has $n_k=w_k n$ members (rounded to an integer), with $w_k>0$ and $\sum_k w_k=1$. The social network $G_n$ is a sparse stochastic block model: a member of $k$ and a member of $l$ are linked independently with probability $\min(c_{kl}/n,1)$, where $C=(c_{kl})$ is a symmetric non-negative matrix. We assume $C$ is irreducible (for example, all $c_{kl}>0$). A member of $k$ then has on average $c_{kl}w_l$ contacts in community $l$. The scaling $c_{kl}/n$ keeps the expected number of contacts bounded as $n$ grows, as in real social networks, and it is the regime in which a message travels many steps before dying out. We write $W=\diag(w)$.

\subsection{Spread}
Messages spread in discrete rounds as \emph{competing independent cascades}. At round 0 each seed adopts its party's message. A person who adopts at round $t$ gets one chance, at round $t+1$, to pass the message to each neighbour who has not yet adopted; each attempt succeeds independently with probability $p\in(0,1]$. A person who receives one or more successful attempts at round $t+1$ adopts at $t+1$. Adoption is permanent.

\paragraph{Tie rule.} If a person receives successful attempts from several informers in the same round, she adopts the message of one of them chosen uniformly at random. We call this the \emph{per-informer} rule: each informer is equally persuasive. An alternative is a fair coin between the \emph{parties} present. The per-informer rule makes the decomposition of \cref{lem:decomp} exact, and it is the rule used in all our simulations; on the village networks the two rules give party shares within 0.2 percentage points of each other.

\paragraph{Offspring matrix and multipliers.} Define
\[
M=p\,C\,W,\qquad M_{kl}=p\,c_{kl}\,w_l .
\]
$M_{kl}$ is the expected number of neighbours in community $l$ to whom a member of $k$ successfully passes the message. Let $\rho=\rho(M)$ be its spectral radius. When $\rho<1$ spread is local (\emph{non-viral}); when $\rho>1$ a single seed reaches a positive share of the population with positive probability (\emph{viral}). In the non-viral regime the \emph{seed multipliers} are
\[
\beta=(I-M)^{-1}\one ,
\]
the expected number of people a lone seed in each community reaches \citep{KR_companion_A}. These are \citeauthor{Sadler_2025}'s (\citeyear{Sadler_2025}) multipliers specialised to the SBM.

\begin{remark}[Only $pC$ matters]\label{rem:p}
All results depend on $p$ and $C$ only through $M=pCW$. One could set $p=1$ and absorb it into $C$, as is usual for SBMs; we keep $p$ because it has a separate empirical meaning (the probability that a contact passes the message on) and because the village calibration varies it.
\end{remark}

\subsection{Parties, information and payoffs}
Two parties, $A$ and $B$, have budgets of $S_A=\sigma_A n$ and $S_B=\sigma_B n$ seeds. Party $A$ chooses how many seeds $A_k$ to place in each community, with $\sum_k A_k=S_A$; similarly $B_k$ for $B$. We work mostly with \emph{densities} $a_k=A_k/n$ and $b_k=B_k/n$, so that $a\in\simplex(\sigma_A)=\{a\in\R^K_+:\one^\top a=\sigma_A\}$. Write $N=a+b$ for total seeding, $T=\sigma_A+\sigma_B$, and $q_k=N_k/w_k$ for the share of community $k$ that are seeds.

\paragraph{Information.} Parties know $(w,C,p)$ but not the realised network. Accordingly, within each community the $A_k+B_k$ seeds are a uniformly random set of members (we require $A_k+B_k\le n_k$; we assume $T<\min_kw_k$, so this constraint never binds and the two strategy sets do not depend on each other), and $A$'s seeds are a uniformly random $A_k$ of them. This is the information structure of \citet{Sadler_2025}.

\paragraph{Payoffs.} Party $A$'s payoff $U_A(a,b)$ is the expected number of people who adopt $A$'s message, and similarly for $B$. Parties move simultaneously and use pure strategies. The benchmark is a \emph{planner} who controls both budgets and maximises total reach $R=U_A+U_B$ over $N\in\simplex(T)$.

\begin{remark}[The game is not constant-sum]\label{rem:constsum}
Total reach $U_A+U_B$ depends on where seeds are placed: seeds in a dense community overlap more and reach fewer people in total. So the game is not constant-sum, and a party's gain is not simply the rival's loss. This is what makes the comparison with the planner meaningful. A vote-share objective $U_A/(U_A+U_B)$ is constant-sum; we discuss it in \citet{KR_companion_A}.
\end{remark}

\paragraph{Tullock contests.} For efforts $x,y\ge 0$, not both zero, the \emph{Tullock contest success function} with exponent $r>0$ gives the first contestant the share $x^r/(x^r+y^r)$ of a prize \citep{Tullock_1980,Skaperdas_1996}. We use only $r=1$, the \emph{lottery} form $x/(x+y)$. \citet{KR_companion_A} shows that with one community our game is exactly a lottery contest whose prize, total reach, depends on total effort.

\Cref{tab:notation} collects the notation and gives an interpretation of each parameter.

\begin{table}[p]
\centering\small
\caption{Notation. Symbols used only inside one proof are defined there.}\label{tab:notation}
\begin{tabular}{>{\raggedright\arraybackslash}p{3.3cm}>{\raggedright\arraybackslash}p{11.1cm}}
\toprule
Symbol & Meaning \\
\midrule
\multicolumn{2}{l}{\emph{Model}}\\
$K$, $w_k$, $W=\diag(w)$ & number of communities; population shares\\
$C=(c_{kl})$, $p$ & link intensities; transmission probability\\
$M=pCW$, $\rho$ & offspring matrix; its spectral radius ($\rho>1$ throughout)\\
$a,b,N=a+b$ & seed densities of $A$, $B$ and in total; $q_k=N_k/w_k$\\
$\varepsilon=\one^\top N$, $\nu=N/\varepsilon$ & total seed density; seeding direction, $\nu\in\Delta=\{\nu\ge0:\one^\top\nu=1\}$\\
$\Zs$ & reallocations $\{z:\one^\top z=0\}$\\
$v_k(N)$ & expected territory of a seed in community $k$ (\cref{def:v}); $F_k$ is the same series at complex or negative densities\\
$A(t)$, $g_t(m)$, $G_m$, $P_m$ & ingredients of the series: reach probability by time $t$; keep factor; $G_m=\diag(g(m))$; $P_m=(MG_1)\cdots(MG_m)$\\
$R(N)$ & total reach per head\\
$\T_k$ & multi-type Poisson Galton--Watson tree with root of type $k$\\
\addlinespace
\multicolumn{2}{l}{\emph{First order (from the companion paper)}}\\
$\psi$, $\ell$ & right and left Perron vectors, $\ell^\top\psi=1$; growth weights\\
$\zeta_l$, $\xi$ & survival probability of $\T_l$; share of the population in the giant component\\
$\tilde M=M\diag(\one-\zeta)$, $\varpi$ & offspring matrix of a cascade that dies out; periphery\\
$X=\psi^\top a$, $Y=\psi^\top b$ & growth-weighted seeding of $A$ and $B$\\
\addlinespace
\multicolumn{2}{l}{\emph{Spectrum and higher orders}}\\
$\lambda_i$, $\varphi_i$, $\ell_i$ & eigenvalues of $M$ in decreasing order (real, since $M$ is similar to a symmetric matrix); right and left eigenvectors; $\varphi=\varphi_2$\\
$\lambda^*$ & $\max_{i\ge2}|\lambda_i|$\\
$\alpha_i$, $\alpha$ & $\log|\lambda_i|/\log\rho$; $\alpha=\alpha_2$\\
$Q=I-\psi\ell^\top$ & projection off the Perron direction\\
$\upsilon$, $\Theta$ & transient term and early-collision matrix of the next-order expansion (\cref{prop:Vnext})\\
$t(N)$, $\tau$, $\bar b$ & saturation depth; its phase, $\tau=\rho^t\,\bar b\,\psi^\top N\in[1,\rho)$; scale constant $\bar b=\rho/((\rho-1)\psi^\top W\psi)$\\
$a_\tau(s)$ & saturation front: limit of the reach probabilities $s$ generations after saturation\\
$y(N)$, $c(N)$, $r(N)$ & Perron coefficient, tilt and remainder in $v=y[\psi+c\varphi+r]$ (\cref{prop:tilt})\\
$\vartheta$, $\vartheta_i$ & log-periodic tilt coefficients, $\vartheta(\rho\tau)=\vartheta(\tau)$\\
$\hat Y_i(\tau)$ & limiting eigen-coefficients of the territory vector at phase $\tau$\\
$\tilde P$ & Doob-transformed (spine) chain, $\tilde P_{kl}=M_{kl}\psi_l/(\rho\psi_k)$\\
\addlinespace
\multicolumn{2}{l}{\emph{Curvature and the exact game}}\\
$\lambda$ & law-of-demand term $z^\top Dv(N)\,z$ along a reallocation (\cref{lem:affine})\\
$\gamma_k$ & curvature $z^\top\nabla^2v_k\,z$ of territory $k$ along a reallocation\\
$\mathcal U(u)$, $\omega(u)$ & protection set of vertex $u$ (\cref{lem:protect}); probability it holds no seed\\
$\eta$ & $W^{-1}z/(\one-q)$, the weight per vertex type in pair counts\\
$\Phi_\varepsilon(s)$ & rescaled territory along a line, $\varepsilon F_k(\varepsilon W^{-1}(\nu+sz))$, used with Montel's theorem\\
\bottomrule
\end{tabular}
\end{table}

\paragraph{Standing assumptions.} Throughout:
\begin{enumerate}[label=(S\arabic*)]
\item\label{S1} $C$ is symmetric, non-negative and irreducible, and $w_k>0$ for every $k$;
\item\label{S2} total seeding is below the smallest community, $T<\min_kw_k$, so every $q_k<1$ and the two strategy sets do not depend on each other.
\end{enumerate}
In the viral regime (\cref{sec:viral}) we also assume
\begin{enumerate}[label=(S\arabic*),resume]
\item\label{S3} $M$ is primitive, which holds under \ref{S1} when some $c_{kk}>0$.
\end{enumerate}
Results that need more (assortativity, $\rho<1$, a spectral condition) say so in their statements.

\subsection{Territories}

\begin{definition}[Territory function]\label{def:v}
For $q\in[0,1]^K$ define $A(-1)=0$, $A(0)=q$ and
\[
A(t)=\one-(\one-q)\circ\exp\bigl(-M A(t-1)\bigr),\qquad t\ge 1,
\]
with $\circ$ and $\exp$ acting entrywise. For $m\ge 1$ let $a(m)=MA(m-2)$, $s(m)=MA(m-1)$,
\[
\phi(a,s)=\int_0^1 e^{-[(1-u)a+us]}\,du=\frac{e^{-a}-e^{-s}}{s-a}\quad(=e^{-a}\text{ if }s=a),
\]
$g_t(m)=(1-q_t)\,\phi\bigl(a_t(m),s_t(m)\bigr)$ and $G_m=\diag(g(m))$. The \emph{territory function} is
\[
v(q)=\one+\sum_{d\ge 1}(MG_1)(MG_2)\cdots(MG_d)\,\one .
\]
For a density vector $N$ we write $v(N)$ for $v(W^{-1}N)$ when no confusion arises.
\end{definition}

The definition has a direct reading on the tree that approximates the network locally. $A_l(t)$ is the probability that a person in community $l$ is reached within $t$ rounds by a message coming from \emph{other} seeds in her own subtree. Our seed's message reaches a person at distance $m$ along a path at round $m$. It keeps her if three things hold: she is not herself a seed (factor $1-q_t$); no rival message reaches her before round $m$ through her other branches (factor $e^{-a_t(m)}$); and she picks our informer among those arriving at round $m$, which has probability $\E[1/(1+J)]=(1-e^{-\lambda})/\lambda$ with $J\sim\text{Poisson}(\lambda)$, $\lambda=s_t(m)-a_t(m)$. The product of these factors is $g_t(m)$, and $\phi$ is the average survival $e^{-x}$ over the window $[a,s]$ of rival arrival intensities. Without other seeds ($q=0$) every $g_t(m)=1$ and $v=\sum_d M^d\one=\beta$.

\begin{theorem}[Large-network territories]\label{thm:L}
Fix $K$, $w$, an irreducible symmetric $C$ and $p$.
\begin{enumerate}[label=(\alph*)]
\item If $\rho(M)<1$, the series converges, $v$ is continuous on $[0,1]^K$, and
\[
\sup_{N}\ \max_{k:\,N_k\ge 1}\ \bigl|v^n_k(N)-v_k(q)\bigr|\longrightarrow 0,\qquad q_l=N_l/n_l,
\]
where the supremum is over all seed vectors.
\item For any $\rho(M)$: if $N^{(n)}_l/n_l\to q_l$ for every $l$, with $q\in[0,1)^K$ and $q\ne0$, then the series converges, $v$ is continuous at $q$, and
\begin{gather*}
N^{(n)}_k\,v^n_k(N^{(n)})/n\longrightarrow w_kq_k\,v_k(q)\quad\text{for every }k,\\
v^n_k(N^{(n)})\to v_k(q)\quad\text{for every }k\text{ with }q_k>0 .
\end{gather*}
\end{enumerate}
\end{theorem}

\begin{lemma}[Territory decomposition]\label{lem:decomp}
Under the per-informer tie rule, for every $n$ and every allocation,
\[
U_A=\sum_k A_k\,v^n_k(A+B),\qquad U_B=\sum_k B_k\,v^n_k(A+B).
\]
The identity holds on any random graph whose law is invariant under permutations of people within communities, including a fixed graph with seeds placed uniformly at random within communities.
\end{lemma}

\begin{proposition}[Total reach]\label{prop:total}
Let $\pi(q)$ be the least fixed point in $[0,1]^K$ of $\pi=\one-(\one-q)\circ\exp(-M\pi)$. If $\rho<1$, or if $q\neq 0$ and $q_l<1$ for every $l$, then
\[
R(N)=\sum_k w_k q_k v_k(q)=\sum_k w_k\pi_k(q).
\]
\end{proposition}

\begin{proposition}[Territories shrink with seeding]\label{prop:mono}
For every $n$, $v^n_k(N)$ is non-increasing in every $N_l$. The expected number of people held by all seeds in community $k$, $H^n_k(N)=N_kv^n_k(N)$, is non-decreasing in $N_k$ and non-increasing in $N_l$, $l\ne k$. In the limit, $v_k(q)$ is non-increasing in every $q_l$ on $[0,1]^K$ if $\rho<1$, and for any $\rho$ on $[0,1)^K\setminus\{0\}$, where $v$ is continuous. If $\rho<1$, $1\le v_k\le\beta_k$.
\end{proposition}

\begin{corollary}[Payoffs and equilibria]\label{cor:payoffs}
Let per-head payoffs be $u_A(a,b)=\sum_k a_k v_k(a+b)$ and $u_B(a,b)=\sum_k b_k v_k(a+b)$. Assume $T<\min_kw_k$. For any $\rho$, $U_A/n\to u_A$ uniformly over all allocations (with $a=A/n$, $b=B/n$), and $u_A$ is continuous. Hence every equilibrium of the limit game is an $\varepsilon_n$-equilibrium of the $n$-person game with $\varepsilon_n\to 0$ per head, and every limit point of $n$-person equilibria is an equilibrium of the limit game.
\end{corollary}

We say that a two-community network is \emph{assortative} if
\begin{equation}\label{eq:assort}
c_{00}+c_{11}\ \ge\ 2c_{01},
\end{equation}
and \emph{row-dominant} if $c_{01}\le\min(c_{00},c_{11})$.

\subsection{The viral regime to first order}

\paragraph{Notation.} Throughout this section $\rho>1$ and $M$ is primitive, which holds when $C$ is irreducible and some $c_{kk}>0$ (as in every village). Let $\psi>0$ and $\ell>0$ be the right and left Perron vectors of $M$ with $\ell^\top\psi=1$, so that $M^m/\rho^m\to\psi\ell^\top$, and let $Q=I-\psi\ell^\top$. Let $\zeta_l$ be the survival probability of the multi-type Poisson Galton--Watson tree with root type $l$, and
\[
\xi=\sum_lw_l\zeta_l,
\]
the share of the population in the giant component. $\psi_k$ measures how fast a cascade started in community $k$ grows in the long run. With $\tilde M=M\diag(\one-\zeta)$, the offspring matrix of a cascade conditioned to die out, let
\[
\varpi_k=(1-\zeta_k)\bigl[(I-\tilde M)^{-1}\one\bigr]_k ,
\]
the expected number of people a seed in $k$ reaches \emph{if} its cascade dies out before joining the giant: the seed's \emph{periphery}. Total seed density is $\varepsilon=\one^\top N$.

\begin{theorem}[Viral territories]\label{thm:V}
Uniformly over seed allocations $N\ge 0$ with $\one^\top N=\varepsilon$, including allocations that leave some communities unseeded,
\[
\max_k\Bigl|\frac{v_k(N)\,(\psi^\top N)}{\xi\,\psi_k}-1\Bigr|\longrightarrow 0\qquad\text{as }\varepsilon\to 0 .
\]
\end{theorem}

\begin{lemma}\label{lem:Vgiant}
$\zeta_l>0$ for every $l$, and $\sup_{N\ge0,\ \one^\top N=\varepsilon}|R(N)-\xi|\to0$ as $\varepsilon\to0$, where $R(N)=\sum_lw_l\pi_l(q)$.
\end{lemma}

\begin{corollary}[A lottery contest]\label{cor:lottery}
Uniformly over allocations with total budget $T\to 0$,
\[
u_A(a,b)=\xi\,\frac{\psi^\top a}{\psi^\top(a+b)}\,\bigl(1+o(1)\bigr).
\]
\end{corollary}

\begin{corollary}[Seed the fastest-growing community]\label{cor:viralseed}
Let $k^*$ be the unique maximiser of $\psi_k$ and fix $r\in(0,\frac12]$. For every $\eta>0$ there is $T_0>0$ such that, whenever $T\le T_0$ and $\sigma_A,\sigma_B\ge rT$, every allocation $a$ with $\|a/\sigma_A-e_{k^*}\|_1\ge\eta$ is strictly worse for $A$ than putting all its seeds in $k^*$, whatever $B$ does. Hence in every equilibrium both parties put at least a share $1-\eta$ of their seeds in $k^*$.
\end{corollary}

\begin{proposition}[Total reach]\label{prop:Vtotal}
Uniformly over $N\ge 0$ with $\one^\top N=\varepsilon$,
\[
R(N)=\xi+\varpi^\top N+O(\varepsilon^2),
\]
and $R$ is real-analytic in $N$ on a one-sided neighbourhood of $0$.
\end{proposition}

\begin{corollary}[Parties and planner target different communities]\label{cor:rent}
Suppose $\varpi$ has a unique maximiser $k^P$. As $T\to0$, the planner's allocation concentrates on $k^P$, while equilibrium allocations concentrate on $k^*=\arg\max_k\psi_k$ (\cref{cor:viralseed}, under its budget condition). If $k^P\ne k^*$, the efficiency loss is
\[
R(N^P)-R(N^E)=T\,(\varpi_{k^P}-\varpi_{k^*})+o(T).
\]
\end{corollary}

The curvature of the lottery game is computed in \cref{prop:lotterycross} (\cref{sec:moderate}).

\begin{lemma}[Symmetric profiles]\label{lem:symR}
At a profile with $a=b=N/2$ and a common reallocation $z\in\Zs$,
\[
\frac{\partial^2u_A(a+tz,b+sz)}{\partial t\,\partial s}=\tfrac12\,z^\top\nabla^2R(N)\,z .
\]
\end{lemma}

\begin{lemma}[Curvature of total reach]\label{lem:Rcurv}
Let $N\ge0$ with $N\ne0$ and $q<\one$, let $\pi=\pi(q)$, and let $\hat w=w\circ(\one-\pi)$, $\hat M=M\diag(\one-\pi)=pC\hat W$, $\hat\beta=(I-\hat M)^{-1}\one$ and $\hat\mu=\hat w\circ\hat\beta$. For every $z\in\R^K$, with $\eta=W^{-1}z/(\one-q)$,
\[
z^\top\nabla^2R(N)\,z=-\Bigl(\bigl\|(I-\hat M)^{-1}\eta\bigr\|_{\hat\mu}^2-\|\eta\|_{\hat\mu}^2\Bigr),\qquad \|x\|_{\hat\mu}^2=\textstyle\sum_k\hat\mu_kx_k^2 .
\]
Equivalently, with $\hat H=p\hat W^{1/2}C\hat W^{1/2}$ and $D=\diag(\hat\beta)$, $R$ is concave at $N$ if and only if $\|I-D^{1/2}\hat HD^{-1/2}\|_2\le1$.
\end{lemma}

\begin{theorem}[Total reach is concave]\label{thm:Rconcave}
Let $K=2$ and $c_{01}\le\min(c_{00},c_{11})$, so that each community links at least as densely within itself as across. Then, below or above the threshold and at every seed allocation $N\ne0$ with $q<\one$, $R$ is concave in $N$, strictly unless $c_{00}=c_{11}=c_{01}$. Hence choices are strategic substitutes at every symmetric profile, at any budget, and the planner's problem has a unique solution.
\end{theorem}

\subsection{Protection sets}

\begin{lemma}[Protection sets]\label{lem:protect}
For each community $k$ there are random finite sets $\mathcal U(u)$, one for each vertex $u$ of the tree $\T_k$, whose joint law does not depend on $q$, such that
\[
v_k(q)=\E\Bigl[\sum_{u\in\T_k}\ \prod_{x\in\mathcal U(u)}\bigl(1-q_{t(x)}\bigr)\Bigr].
\]
The set $\mathcal U(u)$ consists of the vertices on the path from the seed to $u$, excluding the seed itself, and, around the path vertex at depth $m$, the off-path subtrees cut at depth $m-1$ or $m-2$. The depth is chosen by coins that encode the tie rule: each path vertex draws a uniform variable $s$, independently of the others, and given $s$ its off-path children's coins are independent with bias $s$.
\end{lemma}

\begin{proof}[Proof of \cref{lem:protect}]
By \citet{KR_companion_A}, the seed holds a vertex $u_d$ at depth $d$ if and only if every path vertex $u_j$, $1\le j\le d$, satisfies three conditions:
\begin{enumerate}[label=(\alph*)]
\item $u_j$ is not a seed;
\item every off-path child $c$ of $u_j$ has $D(c)\ge j-1$;
\item the tie at $u_j$ is won against the $J_j$ off-path children with $D(c)=j-1$, which happens with probability $1/(1+J_j)$.
\end{enumerate}
Here $D(c)$, the time at which a rival message first reaches $c$ from below, is the distance from $c$ to the nearest seed in its subtree. Write $1/(1+J)=\int_0^1s^J\,ds$. Given $s$, the factor $s^J$ is the probability that each tied child independently passes a coin of bias $s$. So, given $s$, (b) and (c) together say this: for each off-path child $c$, independently given $s$, with probability $s$ the subtree of $c$ to depth $j-2$ is seed-free, and otherwise the subtree to depth $j-1$ is seed-free.

Let $\mathcal U(u_d)$ be the union, over $j$, of $\{u_j\}$ and of these randomly truncated off-path subtrees. Its law does not depend on $q$. The off-path subtrees at different $j$ are disjoint, and seeds are marked independently. So, given the tree, the probability that $u_d$ is held equals the probability that $\mathcal U(u_d)$ contains no seed, averaged over the coins, that is, $\E\bigl[\prod_{x\in\mathcal U(u_d)}(1-q_{t(x)})\mid\text{tree}\bigr]$. (The coins replace the tie coin of the exact tree characterisation in \citet{KR_companion_A}, which picks among the $1+J_j$ informers; they give the same conditional probability.) Summing over $u$ gives the formula.
\end{proof}

So the seed holds $u$ exactly when a random ``protection set'' around the path to $u$ contains no other seed. Two consequences follow. First, a second derivative of $v_k$ is an expected weighted count of pairs in protection sets, as \cref{lem:Rcurv} is for total reach. Second, $v_k$ extends analytically to complex densities, and there it is bounded by its value at a smaller real density. That bound allows a normal-families argument, which upgrades \cref{thm:V} from values to derivatives.

\begin{lemma}[Curvature of territories as a pair count]\label{lem:TCpair}
Let $q\in(0,1)^K$, $z\in\R^K$, $\eta=W^{-1}z/(\one-q)$ (componentwise), and $\omega(u)=\prod_{x\in\mathcal U(u)}(1-q_{t(x)})$. Then
\[
z^\top\nabla v_k(N)=-\E\Bigl[\sum_{u\in\T_k}\omega(u)\sum_{x\in\mathcal U(u)}\eta_{t(x)}\Bigr],\qquad
z^\top\nabla^2v_k(N)\,z=\E\Bigl[\sum_{u\in\T_k}\omega(u)\sum_{x\ne y\in\mathcal U(u)}\eta_{t(x)}\eta_{t(y)}\Bigr].
\]
\end{lemma}

\begin{proof}[Proof of \cref{lem:TCpair}]
Differentiate each product in \cref{lem:protect} along $q+tW^{-1}z$: the first derivative of $\prod_x(1-q_{t(x)}-t\delta_{t(x)})$ at $t=0$ is $-\omega(u)\sum_x\eta_{t(x)}$ and the second is $\omega(u)\sum_{x\ne y}\eta_{t(x)}\eta_{t(y)}$, with $\delta=W^{-1}z$. For complex $\delta'$ with $|\delta'_l|\le q_l/2$, $|1-q_l-\delta'_l|\le1-q_l/2$, so each product is dominated by its value at the real point $q/2$, where the series converges. The series therefore converges uniformly on a complex neighbourhood of $q$, and by Weierstrass's theorem it may be differentiated term by term.
\end{proof}

So convexity of territories (\cref{conj:TC}) says that a weighted count of ordered pairs of distinct vertices in protection sets is non-negative, exactly as concavity of total reach (\cref{lem:Rcurv}) says that the same weighted count over seed-free clusters is. In \citet{KR_companion_A} this is combined with \cref{lem:Rcurv} to show that the law of demand, $\partial(v_0-v_1)/\partial z<0$ along a reallocation, needs only the sum of the two pair counts to be positive. At zero budget below the threshold, the pair count of \cref{lem:TCpair} was positive in all 1{,}000 random networks satisfying \eqref{eq:assort} (computed from a cubic fit of $v$ near $N=0$), and negative in two thirds of disassortative ones. Splitting each protection set into the blocks attached to the path vertices, the pairs across blocks contribute a square, which is non-negative; the pairs within a block reduce to pair counts of truncated subtrees, whose sign depends on how $M$ acts on $d=W^{-1}(1,-1)$. Under $c_{01}\le\min(c_{00},c_{11})$, $Md$ has the sign pattern of $d$, but $M^2d$ need not, and this is where a proof of \cref{conj:TC} must do more work.

\section{Beyond first order: next-order territories and the tilt}\label{sec:viral}

\subsection{The next-order term}

Write $v(N)=\xi\psi/(\psi^\top N)+h(N)$. \Cref{prop:Vtotal} gives $N^\top h=\varpi^\top N+O(\varepsilon^2)$, but $h\ne\varpi$ in general. Its behaviour depends on the second eigenvalue $\lambda_2$ of $M$.

\begin{proposition}[Next-order territories, $|\lambda_2|<1$]\label{prop:Vnext}
Suppose every eigenvalue of $M$ other than $\rho$ has modulus less than 1. As $\varepsilon\to0$, uniformly over $N\ge0$ with $\one^\top N=\varepsilon$,
\[
v(N)=\upsilon+\psi\,\frac{\xi+N^\top(\varpi-\upsilon)}{\psi^\top N}+\xi\Bigl[\psi\,\frac{N^\top\Theta N}{(\psi^\top N)^2}-\frac{\Theta N}{\psi^\top N}\Bigr]+o(1),
\]
where $\upsilon=(I-M)^{-1}Q\one$ and $\Theta=\mathcal{S}W^{-1}$, with
\[
\mathcal{S}x=\sum_{j\ge1}(MQ)^jQ\bigl(\psi\circ L_jx\bigr),\qquad L_j=\rho^{-j}\Bigl(I+\sum_{i=1}^{j-1}M^i+\tfrac12M^j\Bigr).
\]
\end{proposition}

\begin{lemma}[An exact identity]\label{lem:Videntity}
Let $V_m=\sum_{d\ge m}(MG_{m+1})\cdots(MG_d)\one$, the expected future territory below a vertex that the root holds at depth $m$, and $e_j=\one-g(j)$. Then $V_{j-1}=\one+MV_j-M(e_j\circ V_j)$, so for every $m$
\[
v=V_0=\sum_{j<m}M^j\one+M^mV_m-\sum_{j=1}^mM^j(e_j\circ V_j).
\]
If $|\lambda_2|<1$, then $Qv=(I-M)^{-1}Q\one-\sum_{j\ge1}M^jQ(e_j\circ V_j)$ and $\ell^\top v=(R(N)-N^\top Qv)/(\psi^\top N)$.
\end{lemma}

\begin{proof}
The recursion is the definition of $V$ with $G_j=I-\diag(e_j)$; iterating gives the identity. $V_m\to(I-M\diag(\one-\pi))^{-1}\one$, which is bounded, and $M^mQ\to0$ when $|\lambda_2|<1$; letting $m\to\infty$ gives the formula for $Qv$. The last formula is $N^\top v=R(N)$ (\cref{prop:total}) with $v=(\ell^\top v)\psi+Qv$.
\end{proof}

\begin{proof}[Proof of \cref{prop:Vnext}]
The proof uses Steps 1--5 of the proof of \cref{prop:tilt} below, which do not depend on this one.
Let $\mu=\max_{i\ge2}|\lambda_i|<1$. Since $M$ is similar to a symmetric matrix, $\|M^jQ\|\le C\mu^j$. Choose the saturation time $t$ as in Step 1 of the proof of \cref{prop:tilt}. Steps 1--5 of that proof do not use $\lambda_2>1$: they hold verbatim with $\lambda_2$ replaced by $1$ in the bound on $E(m)$, which becomes $C\varepsilon(m+1)$. They give, uniformly over $N\ge0$ with $\one^\top N=\varepsilon$:
\begin{itemize}
\item $e_m\le C\varepsilon\rho^m$ for all $m$;
\item $V_m\le C\rho^{t-m}$ for $m\le t$;
\item $V_m$ is bounded for $m\ge t$.
\end{itemize}
Hence $|e_j\circ V_j|\le C$ for every $j$ and $\varepsilon$.

\emph{Step A (the series).} By \cref{lem:Videntity}, since $M^mQV_m\to0$,
\[
Qv=\upsilon-\sum_{j\ge1}M^jQ(e_j\circ V_j),
\]
and the $j$-th term is bounded by $C\mu^j$, uniformly in $\varepsilon$ and $N$.

\emph{Step B (each term).} Fix $j$ and let $\varepsilon\to0$.
\begin{itemize}
\item By Step~2 of the proof of \cref{prop:tilt}, $0\le\sum_{i\le m}M^iq-A(m)\le C\varepsilon^2\rho^{2m}$, so $A(m)=\sum_{i\le m}M^iq+O(\varepsilon^2)$ for fixed $m$. Expanding the keep factor to first order gives $e_j=q+\sum_{i=1}^{j-1}M^iq+\frac12M^jq+O(\varepsilon^2)=\varepsilon\rho^jL_jW^{-1}\nu+O(\varepsilon^2)$, where $\nu=N/\varepsilon$.
\item Projecting the recursion of \cref{lem:Videntity} on $\ell$ gives $\ell^\top V_j=\rho^{-j}\ell^\top v+O(1)$, because every bracket in \eqref{eq:modeid} is bounded. Projecting on $\ell_i$ for $i\ge2$ and summing forward gives $\ell_i^\top V_j=\sum_{k>j}\lambda_i^{k-j-1}\bigl[\ell_i^\top\one-\lambda_i\ell_i^\top(e_k\circ V_k)\bigr]=O(1)$. Hence $V_j=\rho^{-j}(\ell^\top v)\psi+O(1)$.
\item By \cref{thm:V}, $\ell^\top v\,\psi^\top N\to\xi$.
\end{itemize}
Since $\varepsilon^2V_j\le C\varepsilon^2\rho^t\to0$, it follows that
\[
e_j\circ V_j\to\xi\,\bigl(\psi\circ L_jW^{-1}\nu\bigr)/(\psi^\top\nu),
\]
uniformly in $\nu$.

\emph{Step C (limit).} By dominated convergence,
\[
Qv\to\upsilon-\xi\sum_{j\ge1}(MQ)^jQ\bigl(\psi\circ L_jW^{-1}\nu\bigr)/(\psi^\top\nu)=\upsilon-\xi\,\Theta N/(\psi^\top N),
\]
uniformly over $N$; we used $M^jQ=(MQ)^jQ$.

\emph{Step D (Perron part).} Since $v=(\ell^\top v)\psi+Qv$ and $N^\top v=R$, we have $\ell^\top v=(R-N^\top Qv)/(\psi^\top N)$. By \cref{prop:Vtotal}, $R=\xi+\varpi^\top N+O(\varepsilon^2)$, and by Step C, $N^\top Qv=N^\top\upsilon-\xi N^\top\Theta N/(\psi^\top N)+o(\varepsilon)$. Substituting gives the formula, with the $o(1)$ uniform over $N\ge0$ with $\one^\top N=\varepsilon$.
\end{proof}

The series for $\mathcal{S}$ converges geometrically, because $(MQ)^j$ decays like $|\lambda_2|^j$ and $L_j$ is bounded. The proof above rests on an exact identity for the territory series, \cref{lem:Videntity}, and on uniform bounds from the analysis of the saturation front in the proof of \cref{prop:tilt}.

\paragraph{Reading.} To next order, a seed's territory has four parts:
\begin{itemize}
\item its share of the giant;
\item a \emph{transient} term $\upsilon_k$, the non-Perron part of a lone seed's early growth;
\item a correction to the pot, $N^\top(\varpi-\upsilon)$, which makes territories add up to total reach;
\item an \emph{early-collision} term.
\end{itemize}
In the early-collision term, seeds of type $l$ reduce a type-$k$ seed's share of the giant by about $\xi\Theta_{kl}/(\psi^\top N)$, because they collide with its cascade before it has settled into the Perron direction. These collisions move giant share between seeds without changing the total. The matrix $\Theta$ plays the role above the threshold that the crowding matrix $\Gh$ plays below it.

\paragraph{Accuracy.} Against the exact formula, \cref{prop:Vnext} is accurate to between $4\times10^{-6}$ and $2\times10^{-4}$ at $\varepsilon=10^{-5}$ when $|\lambda_2|\le0.56$, over five random networks and fifteen seed directions. It converges more slowly when $|\lambda_2|$ is near 1, roughly like $\varepsilon^{\log(1/|\lambda_2|)/\log\rho}$. The exact formula itself agrees with simulation on finite networks in the viral regime (\cref{app:viralnum}). \Cref{tab:viralacc} shows that the expansion is excellent at seed densities up to about 1\% when $|\lambda_2|$ is well below 1, but fails at densities of several percent.

\begin{table}[t]
\centering\small
\caption{Relative error of the viral expansions against the exact territory formula ($\rho=1.5$, two communities, three networks, worst case over three seed directions)}\label{tab:viralacc}
\begin{tabular}{lcc}
\toprule
Total seed density & Leading term (\cref{thm:V}) & With next-order term (\cref{prop:Vnext})\\
\midrule
$10^{-3}$ & 1--11\% & 0.00--4.8\%\\
$10^{-2}$ & 9--49\% & 0.1--42\%\\
$4\times10^{-2}$ & 29--75\% & 1.7--103\%\\
$0.3$ & 72--93\% & 29--566\%\\
\bottomrule
\end{tabular}
\end{table}

\paragraph{When $\lambda_2>1$.} If the network is assortative enough that $\lambda_2>1$, $h$ diverges and the split of the giant departs from the Perron split by a relative amount of order $\varepsilon^{1-\alpha}$, with $\alpha=\log\lambda_2/\log\rho$. \Cref{sec:tilt} characterises this correction. With two communities, $\lambda_2>1$ forces each community to be viral on its own ($M_{kk}>1$ for both $k$, since the eigenvalues of the symmetric matrix $pW^{1/2}CW^{1/2}$ interlace its diagonal), but not conversely; with three or more communities neither implication holds.

\subsection{When the second eigenvalue exceeds 1: the tilt}\label{sec:tilt}

The eigenvalues of $M$ are real, since $M$ is similar to the symmetric matrix $pW^{1/2}CW^{1/2}$. In the villages of \cref{sec:villages}, $\lambda_2>1$ in most cases once $p\ge0.2$, so this case matters in practice.

\paragraph{The second-mode tilt.} Let $\varphi$ be the right eigenvector for $\lambda_2$ and $\alpha=\log\lambda_2/\log\rho\in(0,1)$.

Let $\bar b=\rho/((\rho-1)\,\psi^\top W\psi)$, and let $\ell_2=W\varphi/(\varphi^\top W\varphi)$ be the left eigenvector for $\lambda_2$, so that $\ell_2^\top\varphi=1$. The eigenvector equations leave the scales of $\psi$ and $\varphi$ free; fix them once and for all (our computations use $\one^\top\psi=1$ and $\max_k|\varphi_k|=1$). The function $\vartheta$ below depends on this choice, but the products $c(N)\varphi$ and $y(N)\psi$, and hence the territories, do not: rescaling $\psi$ by $\kappa>0$ replaces $\vartheta(x)$ by $\kappa^\alpha\vartheta(\kappa x)$, and rescaling $\varphi$ by $\kappa'\ne0$ replaces $\vartheta$ by $\vartheta/\kappa'$.

\begin{theorem}[Tilted lottery, $\rho>\lambda_2>1$]\label{prop:tilt}
Suppose $\lambda_2$ is simple and every other eigenvalue of $M$ is smaller than $\lambda_2$ in modulus. There is a continuous function $\vartheta$ on $(0,\infty)$, determined by $M$ and the scales of $\psi$ and $\varphi$, with $\vartheta(\rho\tau)=\vartheta(\tau)$, such that, uniformly over $N\ge0$ with $\one^\top N=\varepsilon$, as $\varepsilon\to0$,
\begin{gather*}
v(N)=y(N)\bigl[\psi+c(N)\,\varphi+r(N)\bigr],\\
c(N)=(\psi^\top N)^{1-\alpha}\bigl(\vartheta(\bar b\,\psi^\top N)+o(1)\bigr),\qquad \|r(N)\|=o\bigl((\psi^\top N)^{1-\alpha}\bigr),
\end{gather*}
and $y(N)\,\psi^\top N\to\xi$. Hence, to this order, $u_A=R(N)\,\tilde\psi^\top a/\tilde\psi^\top N$ with $\tilde\psi=\psi+c(N)\varphi$: a lottery contest whose weights are tilted by the second mode, by an amount that grows with the growth-weighted seeding $\psi^\top N$.
\end{theorem}

\begin{proof}[Proof of \cref{prop:tilt}]
Let $\varphi_i,\ell_i$ be right and left eigenvectors with $\ell_i^\top\varphi_j=\delta_{ij}$, so that $\varphi_1=\psi$, $\varphi_2=\varphi$ and $\ell_1=\ell=W\psi/(\psi^\top W\psi)$. Let $F_q(x)=\one-(\one-q)\circ e^{-Mx}$, so that $A(m)=F_q(A(m-1))$ with $A(0)=q$; write $F_0$ for $F_q$ with $q=0$. Let $e_m=\one-g(m)$ and $V_m$ be as in \cref{lem:Videntity}.

\emph{Step 0 (exact decomposition).} $v=\sum_iy_i\varphi_i$ with $y_i=\ell_i^\top v$. Projecting the recursion of \cref{lem:Videntity} on $\ell_i$ gives, for every $m\ge0$,
\begin{equation}\label{eq:modeid}
y_i=\lambda_i^m\ell_i^\top V_m+\sum_{j=1}^m\lambda_i^{j-1}\bigl[\ell_i^\top\one-\lambda_i\ell_i^\top(e_j\circ V_j)\bigr].
\end{equation}

\emph{Step 1 (saturation time).} Let $t$ be the integer with $\tau:=\rho^t\,\bar b\,\psi^\top N\in[1,\rho)$. Since $\ell^\top q=\psi^\top N/(\psi^\top W\psi)$, we have $\tau=\rho^{t+1}\ell^\top q/(\rho-1)$. Moreover $\psi^\top N\asymp\varepsilon$, so $t\to\infty$ and $\varepsilon\rho^t\le C$.

\emph{Step 2 (linear phase).} Let $B(m)=\sum_{j\le m}M^jq$. Since $F_q(x)\le q+Mx$, induction gives $A\le B$. Using $0\le y-(1-e^{-y})\le y^2/2$,
\[
B(m)-A(m)\le M\bigl(B(m-1)-A(m-1)\bigr)+C\varepsilon^2\rho^{2m},\qquad\text{so}\qquad 0\le B(m)-A(m)\le C\varepsilon^2\rho^{2m}.
\]
In the eigenbasis, $B(m)=\rho^{m-t}\tau\psi+E(m)$ with $|E(m)|\le C\varepsilon(m+1)\lambda_2^m$. Hence $|A(t-L)-\rho^{-L}\tau\psi|\le C\rho^{-2L}+Ct(\lambda_2/\rho)^t$.

\emph{Step 3 (the front).} For $x,y\ge0$, $|F_q(x)-F_q(y)|\le M|x-y|$ entrywise, so
\[
|F_q^n(x)-F_0^n(y)|\le M^n|x-y|+\sum_{j<n}M^jq .
\]
Since $|F_0(\rho^{-L-1}\tau\psi)-\rho^{-L}\tau\psi|\le C\tau^2\rho^{-2L}$, the sequence $F_0^{L+s}(\rho^{-L}\tau\psi)$ is Cauchy in $L$, with increments at most $C\tau^2\rho^{s-L}$. Its limit $a_\tau(s)$ satisfies:
\begin{itemize}
\item $a_\tau(s+1)=F_0(a_\tau(s))$, $a_{\rho\tau}(s)=a_\tau(s+1)$ and $a_\tau(s)\le\rho^s\tau\psi$;
\item $a_\tau$ is continuous and nondecreasing in $\tau$, and the convergence is uniform for $\tau\in[1,\rho]$;
\item $a_\tau(s)$ increases in $s$ (because $F_0$ is monotone and $F_0(x)\ge x$ at the starting points $x=\rho^{-L}\tau\psi$ for large $L$, so each orbit $F_0^n(x)$ is nondecreasing in $n$, and so is the limit) to a nonzero fixed point of $F_0$. It is nonzero because, by the Cauchy bound, $a_\tau(s)\ge\rho^s\tau\psi-C\tau^2\rho^{2s}>0$ for $s$ very negative.
\end{itemize}
That fixed point is $\zeta$. By irreducibility every nonzero fixed point is positive. If $x,y$ are positive fixed points and $\theta=\min_kx_k/y_k<1$ is attained at $k$, then $x_k=F_0(x)_k\ge F_0(\theta y)_k>\theta F_0(y)_k=\theta y_k$, a contradiction; so $x\ge y$, and by symmetry $x=y$.

\emph{Step 4 (the saturation front converges).} For fixed $s$ and $L\ge|s|$, Steps 2 and 3 give
\[
|A(t+s)-F_0^{L+s}(\rho^{-L}\tau\psi)|\le C\rho^{L+s}\bigl[\rho^{-2L}+t(\lambda_2/\rho)^t+\varepsilon\bigr].
\]
So $\limsup_{\varepsilon\to0}\sup_N|A(t+s)-a_\tau(s)|\le C\rho^{s-L}$ for every $L$, and the limit is $0$.

\emph{Step 5 (losses and future values).} Since $A$ is nondecreasing, $a(m)\le s(m)$, so $\phi(a(m),s(m))\ge e^{-s(m)}$ and $e_m=\one-g(m)\le q+(\one-e^{-s(m)})\le q+MA(m-1)$. By Step~2, $A(m-1)\le B(m-1)\le C\varepsilon\rho^m$, so $e_m\le C\varepsilon\rho^m$; the tie factor $T(\lambda)=(1-e^{-\lambda})/\lambda$ satisfies $1-T(\lambda)\le\lambda$. By Step 4, $e_{t+s}\to\hat e_\tau(s):=\one-e^{-Ma_\tau(s-2)}\circ T\bigl(M(a_\tau(s-1)-a_\tau(s-2))\bigr)$.

Since $\rho(M\diag(\one-\zeta))<1$ (\cref{lem:Vgiant}), there are $\delta>0$, $r<1$ and a monotone weighted max-norm with $\|M\diag(x)\|\le r$ whenever $0\le x\le e^{-M(\zeta-\delta\one)}$. Choose $S_0$ with $a_1(S_0-2)\ge\zeta-\frac\delta2\one$. For small $\varepsilon$ and $m\ge t+S_0$, we have $g(m)\le e^{-MA(m-2)}\le e^{-M(\zeta-\delta\one)}$, because $A$ is nondecreasing and $a_\tau\ge a_1$. Hence:
\begin{itemize}
\item $V_m$ is bounded uniformly for $m\ge t+S_0$;
\item $V_m\le C\rho^{t-m}$ for $m\le t$, so $|e_m\circ V_m|\le C\varepsilon\rho^t\le C$ for $m\le t$;
\item by dominated convergence, $V_{t+s}\to\mathcal V_\tau(s):=\sum_{n\ge0}\prod_{i=s+1}^{s+n}\bigl(M\diag(\one-\hat e_\tau(i))\bigr)\one$.
\end{itemize}

\emph{Step 6 (limits of the coefficients).} By \eqref{eq:modeid} with $m=t$,
\[
\lambda_i^{-t}y_i=\ell_i^\top V_t+\sum_{s=1-t}^{0}\lambda_i^{s-1}\bigl[\ell_i^\top\one-\lambda_i\ell_i^\top(e_{t+s}\circ V_{t+s})\bigr].
\]
\begin{itemize}
\item For $i=1,2$, each term is bounded by $C\lambda_i^s$, which is summable over $s\le0$ since $\lambda_i>1$. By Steps 4 and 5 and dominated convergence, $\lambda_i^{-t}y_i-\hat Y_i(\tau)\to0$, where
\[
\hat Y_i(\tau)=\ell_i^\top\mathcal V_\tau(0)+\sum_{s\le0}\lambda_i^{s-1}\bigl[\ell_i^\top\one-\lambda_i\ell_i^\top(\hat e_\tau(s)\circ\mathcal V_\tau(s))\bigr].
\]
$\hat Y_i$ is continuous in $\tau$: each term of the series is continuous in $\tau$ by Steps 3 and 5, and the bounds of Step 5 hold uniformly for $\tau\in[1,\rho]$, so the terms are dominated by $C\lambda_i^s$ uniformly in $\tau$ and dominated convergence applies. The convergence is uniform over $N$: pass to subsequences along which $\tau\to\tau^*$, and use this continuity.
\item For $i\ge3$, the same bound gives $y_i=O(|\lambda_i|^t)$ if $|\lambda_i|>1$, and $|y_i|\le C(t+1)$ if $|\lambda_i|\le1$. So $y_i/y_1=o((\lambda_2/\rho)^t)$.
\end{itemize}

\emph{Step 7 (identification).} By \cref{thm:V}, $\ell^\top v\,\psi^\top N/\xi\to\ell^\top\psi=1$, and $\rho^{-t}/\psi^\top N=\bar b/\tau$. Hence $\hat Y_1(\tau)=\xi \bar b/\tau>0$. Then
\[
c=\frac{y_2}{y_1}=(\lambda_2/\rho)^t\Bigl[\frac{\hat Y_2(\tau)}{\hat Y_1(\tau)}+o(1)\Bigr],\qquad (\lambda_2/\rho)^t=\rho^{-t(1-\alpha)}=(\bar b\,\psi^\top N/\tau)^{1-\alpha},
\]
so $c=(\psi^\top N)^{1-\alpha}[\vartheta(\tau)+o(1)]$ with $\vartheta(\tau)=\bar b^{-\alpha}\tau^\alpha\hat Y_2(\tau)/\xi$. Shifting the front, $a_{\rho\tau}(s)=a_\tau(s+1)$; together with \eqref{eq:modeid} at $s=1$ this gives $\hat Y_2(\tau)=\lambda_2\hat Y_2(\rho\tau)$. Since $\rho^\alpha=\lambda_2$, it follows that $\vartheta(\rho\tau)=\vartheta(\tau)$, and therefore $\vartheta(\tau)=\vartheta(\bar b\,\psi^\top N)$. Finally $r=\sum_{i\ge3}(y_i/y_1)\varphi_i$, and the payoff formula follows from \cref{lem:decomp} with $y$ fixed by $N^\top v=R$.
\end{proof}

Seeds saturate the network after about $t$ generations, where $\rho^t\,\bar b\,\psi^\top N\asymp1$. Every territory vector is a combination of the eigenvectors. Its Perron coefficient is of order $\rho^t$ and its second-mode coefficient of order $\lambda_2^t$, and their ratio is of order $(\lambda_2/\rho)^t\asymp(\psi^\top N)^{1-\alpha}$. The proof above shows that the saturation front converges to a universal orbit of the map $x\mapsto\one-e^{-Mx}$ that leaves $0$ along $\psi$. Both coefficients, once rescaled, therefore converge to limits that depend on the seeding only through $\psi^\top N$, and the proof gives $\vartheta$, the \emph{tilt coefficient}, in closed form as a series along this orbit. Discrete generations make $\vartheta$ log-periodic in $\psi^\top N$, but its oscillation is negligible: below $10^{-6}$ in the networks we computed. (For a negative eigenvalue below $-1$ the coefficient is anti-periodic instead, and its oscillation is not small; see \cref{thm:spectral}.) If several eigenvalues exceed 1, each adds a term of the same form with its own exponent. The theorem does not determine the sign of $\vartheta$.

\paragraph{Checks.} With two communities, the closed form gives $\vartheta=1.0487$ when $\rho=2$, $\lambda_2=1.50$, and $\vartheta=0.6031$ when $\rho=3$, $\lambda_2=2.25$. Extrapolating territories computed from the exact formula at $\varepsilon=10^{-4}$ to $10^{-6}$ gives 1.042--1.051 and 0.596--0.603 across four seed directions. With three communities and $\lambda_3<1$, the second mode explains the deviation from the Perron split to within 0.2\% at $\varepsilon=10^{-6}$. When $\lambda_3>1$ as well, modes 2 and 3 together explain it to within 0.05\%.

\paragraph{Uniformity.} The $o(1)$ terms in \cref{prop:tilt} are uniform over seedings and, by \cref{prop:unif} below, over compact sets of networks that satisfy its hypotheses. They are not uniform up to the boundary of the hypotheses: they degrade, for example, as cross links vanish (see the example below \cref{conj:tilt}), or as $|\lambda_2|$ approaches 1 or $|\lambda_3|$.

\paragraph{Every spectrum: rates and anti-periodic corrections.} The proof of \cref{prop:tilt} does not need $\lambda_2>1$; it bounds every eigen-coefficient of the territory vector. Let $\lambda^*=\max_{i\ge2}|\lambda_i|<\rho$ and, for $|\lambda_i|>1$, $\alpha_i=\log|\lambda_i|/\log\rho$.

\begin{theorem}[Spectral expansion of territories]\label{thm:spectral}
Assume $\rho>1$ and $M$ primitive, and let $t=t(N)$ be the saturation depth of \cref{prop:tilt}. Uniformly over $N\ge0$ with $\one^\top N=\varepsilon$,
\[
v(N)=y(N)\Bigl[\psi+\sum_{i\ge2:\ |\lambda_i|>1}(\operatorname{sgn}\lambda_i)^{t}\,(\psi^\top N)^{1-\alpha_i}\bigl(\vartheta_i(\tau)+o(1)\bigr)\varphi_i+r(N)\Bigr],
\]
with $|r(N)|=O\bigl(\varepsilon\,(1+t\,\one_{=1})\bigr)$, where $\one_{=1}=\one\{|\lambda_i|=1\text{ for some }i\ge2\}$, continuous functions $\vartheta_i$ determined by $M$ and the scales of the eigenvectors, and $y(N)\,\psi^\top N=\xi+O\bigl(\varepsilon(1+t\,\one_{=1})+(\lambda^*/\rho)^t\one\{\lambda^*>1\}\bigr)$. Each $\vartheta_i$ extends to a continuous function on $(0,\infty)$ with $\vartheta_i(\rho\tau)=(\operatorname{sgn}\lambda_i)\,\vartheta_i(\tau)$, so that $(\operatorname{sgn}\lambda_i)^t\vartheta_i(\tau)=\vartheta_i(\bar b\,\psi^\top N)$: the coefficient is log-periodic if $\lambda_i>1$ and log-anti-periodic if $\lambda_i<-1$. In the second case, unless $\vartheta_i\equiv0$, it has a zero in every interval $[x,\rho x]$. Consequently the error of the lottery approximation in \cref{thm:V} is at most
\[
\max_k\Bigl|\frac{v_k\,\psi^\top N}{\xi\psi_k}-1\Bigr|=\begin{cases}O(\varepsilon)&\lambda^*<1,\\ O(\varepsilon\log(1/\varepsilon))&\lambda^*=1,\\ O(\varepsilon^{1-\alpha^*})&\lambda^*>1,\ \alpha^*=\log\lambda^*/\log\rho .\end{cases}
\]
These are upper bounds. When $\lambda^*>1$ the third is attained along seedings at which some $\vartheta_i$ with $|\lambda_i|=\lambda^*$ does not vanish; by \cref{thm:tiltsign} this is every seeding when $K=2$, $\lambda_2=\lambda^*>1$ and the mean degrees differ, $d_0\ne d_1$. (If $d_0=d_1$, then $\psi\propto\one$ and $\vartheta\equiv0$ by \cref{lem:equitable}, so the third rate is not attained.)
\end{theorem}

\begin{proof}[Proof of \cref{thm:spectral}]
Steps 1--5 of the proof of \cref{prop:tilt} hold for any spectrum, with $\lambda_2$ replaced by $\max(\lambda^*,1)$ in the bound on $E(m)$; Step~4 uses only $\lambda^*<\rho$, which holds by primitivity. They give $|e_j\circ V_j|\le C$ for all $j$. Write $v=\sum_iy_i\varphi_i$ with $y_i=\ell_i^\top v$, and apply \eqref{eq:modeid} with $m=t$.
\begin{itemize}
\item If $|\lambda_i|>1$, every term of $\lambda_i^{-t}y_i$ is bounded by $C|\lambda_i|^s$, which is summable over $s\le0$. Dominated convergence gives $\lambda_i^{-t}y_i-\hat Y_i(\tau)\to0$, exactly as in Step~6.
\item If $|\lambda_i|=1$, $|y_i|\le C(t+1)$.
\item If $|\lambda_i|<1$, $|y_i|\le C$.
\end{itemize}
With $y=y_1$ and $\rho^t\asymp1/\psi^\top N$, $y_i/y_1=(\lambda_i/\rho)^t[\hat Y_i/\hat Y_1+o(1)]=(\operatorname{sgn}\lambda_i)^t(\psi^\top N)^{1-\alpha_i}(\vartheta_i+o(1))$, with $\vartheta_i(\tau)=(\bar b/\tau)^{1-\alpha_i}\hat Y_i(\tau)/\hat Y_1(\tau)$. The remaining coefficients are $O(\rho^{-t}(1+t\,\one_{=1}))=O(\varepsilon(1+t\,\one_{=1}))$. For $y_1$, mass transport gives $y_1\psi^\top N=R(N)-\sum_{i\ge2}y_i\varphi_i^\top N$. Here $R=\xi+O(\varepsilon)$ by \cref{prop:Vtotal}, and $|y_i\varphi_i^\top N|\le C\varepsilon|y_i|$, which is $O((|\lambda_i|/\rho)^t)$, $O(\varepsilon t)$ or $O(\varepsilon)$ in the three cases. The rate follows by substituting into $v_k\psi^\top N/(\xi\psi_k)=(y_1\psi^\top N/\xi)\bigl(1+\sum_{i\ge2}(y_i/y_1)\varphi_{ik}/\psi_k\bigr)$, with $(|\lambda_i|/\rho)^t\asymp\varepsilon^{1-\alpha_i}$ and $t\asymp\log(1/\varepsilon)$.

For the extension, define $\hat Y_i(\tau)$ by the series of Step~6 of the proof of \cref{prop:tilt} for every $\tau>0$, and $\vartheta_i(\tau)=(\bar b/\tau)^{1-\alpha_i}\hat Y_i(\tau)/\hat Y_1(\tau)$. The shift argument of Step~7 does not use the sign of $\lambda_i$: $a_{\rho\tau}(s)=a_\tau(s+1)$ and \eqref{eq:modeid} give $\hat Y_i(\tau)=\lambda_i\hat Y_i(\rho\tau)$, while $\hat Y_1(\tau)=\rho\hat Y_1(\rho\tau)$. Since $\rho^{\alpha_i}=|\lambda_i|$, this gives $\vartheta_i(\rho\tau)=(\operatorname{sgn}\lambda_i)\vartheta_i(\tau)$, and with $\bar b\,\psi^\top N=\rho^{-t}\tau$ the identity $(\operatorname{sgn}\lambda_i)^t\vartheta_i(\tau)=\vartheta_i(\bar b\,\psi^\top N)$ follows. If $\lambda_i<-1$, $\vartheta_i(x)$ and $\vartheta_i(\rho x)$ have opposite signs, so the intermediate value theorem gives a zero in $[x,\rho x]$. Repeated eigenvalues cause no difficulty: $M$ is diagonalisable, and the expansion runs over a basis of eigenvectors, one coefficient for each.
\end{proof}

The three cases are what the next-order theory sees. When every $|\lambda_i|<1$, the correction is the $O(1)$ term of \cref{prop:Vnext}. At $\lambda^*=1$, that term diverges logarithmically. Above it, the correction is the tilt of \cref{prop:tilt}, one term for each eigenvalue outside the unit disc. A \emph{negative} eigenvalue below $-1$, which occurs in strongly disassortative networks, gives a coefficient that is anti-periodic rather than periodic: $\vartheta_i(\rho x)=-\vartheta_i(x)$. Seedings whose values of $\psi^\top N$ differ by a factor $\rho$ therefore receive corrections of opposite sign. Because $\vartheta_i$ is continuous, the correction also passes through zero within every factor $\rho$ of $\psi^\top N$. So its sign is set by the phase of $\psi^\top N$, not by the number of generations before saturation alone, and its oscillation is as large as its amplitude. For example, with $w=(0.4,0.6)$, $c_{00}=1$, $c_{01}=10$, $c_{11}=1.5$ and $\rho=3$, so that $\lambda_2=-2.30$, $\vartheta_2$ ranges over $\pm8.5\times10^{-4}$ (with $\one^\top\psi=1$ and $\max_k|\varphi_k|=1$) and changes sign near $\log_\rho\tau\approx0.92$ in each period. The sign of this term depends on the fine-scale phase of the seeding, which the parties control, so comparative statics built on it are fragile. Numerically, with $\lambda^*=1$ exactly, the deviation grows like $8.7\,\varepsilon\log(1/\varepsilon)$. With $\lambda=(3.01,-2.36)$, the gap between the two communities' deviations alternates in sign at every step $\varepsilon\mapsto\rho\varepsilon$ from $10^{-9}$ to $10^{-6}$, with a stable amplitude; these steps keep the phase fixed, as anti-periodicity predicts. In other disassortative networks the alternation rides on a non-alternating second-order term, of order $\varepsilon^{2(1-\alpha_i)}$.

\paragraph{The tilt flattens the contest.} With two communities its direction is determined.

\begin{theorem}[Direction of the tilt]\label{thm:tiltsign}
Let $K=2$, $\rho>\lambda_2>1$, and let community 1 have the higher mean degree, $d_1>d_0$ with $d_k=\sum_lc_{kl}w_l$. Then $\psi_0<\psi_1$ and $\vartheta(\tau)\,(\varphi_0/\psi_0-\varphi_1/\psi_1)>0$ for every $\tau$. Hence there is $\kappa>0$ such that, for small $\varepsilon$ and every allocation,
\[
\frac{v_0(N)/v_1(N)}{\psi_0/\psi_1}-1\ \ge\ \kappa\,(\psi^\top N)^{1-\alpha}.
\]
\end{theorem}

\begin{proof}[Proof of \cref{thm:tiltsign}]
Write $r(x)=x_0/x_1$ and $\pi^*=\psi_0/\psi_1$. We use the notation of the proof of \cref{prop:tilt}: $a_\tau$ is the front, $u(s)=Ma_\tau(s)$, $\hat g=\one-\hat e_\tau$ and $\mathcal V=\mathcal V_\tau$.

(a) \emph{Signs.} $M_{01}>0$ by irreducibility, and $\det M=\rho\lambda_2>0$, so $c_{00}c_{11}>c_{01}^2$.
\begin{itemize}
\item If $c_{11}<c_{01}$, then $c_{00}>c_{01}$ and $d_0-d_1=(c_{00}-c_{01})w_0+(c_{01}-c_{11})w_1>0$, a contradiction. Hence $M_{11}\ge M_{01}$.
\item Row $k$ of $M$ sums to $pd_k$. If $\psi_0\ge\psi_1$, then $M\psi=\rho\psi$ gives $(M_{11}-M_{01}-\rho)(\psi_0-\psi_1)=p(d_1-d_0)\psi_0>0$. This is impossible, since $M_{11}\le\rho$ and $M_{01}>0$. So $\pi^*<1$.
\end{itemize}

(b) \emph{A cone.} If $x\ge0$ and $x_0\le x_1$, then $(Mx)_1-(Mx)_0=p(d_1-d_0)x_0+(M_{11}-M_{01})(x_1-x_0)\ge0$, strictly if $x_0>0$.

(c) \emph{The front is ordered.} The starting point $\rho^{-L}\tau\psi$ has $x_0<x_1$, and $F_0$ preserves $\{x_0\le x_1\}$ by (b). So $a_{\tau,0}(s)\le a_{\tau,1}(s)$, and since $a_\tau(s)>0$, (b) gives $u_0(s)<u_1(s)$ for every $s$.

(d) \emph{Keep factors are ordered.} $\hat g(s)=(e^{-u(s-2)}-e^{-u(s-1)})/(u(s-1)-u(s-2))$ is the average of $e^{-x}$ over $[u(s-2),u(s-1)]$. This average is strictly decreasing in both endpoints, so $\hat g_0(s)>\hat g_1(s)$ for every $s$.

(e) \emph{Ratio steps.} For $x\ge0$ with $r(x)\ge\pi^*$:
\begin{itemize}
\item $r(g\circ x)=r(x)\,g_0/g_1$;
\item $r(Mx)-\pi^*=\lambda_2(r(x)-\pi^*)/(M_{10}r(x)+M_{11})$, because $M_{00}+M_{11}=\rho+\lambda_2$ and $M_{10}\pi^*+M_{11}=\rho$ (so $M_{00}\pi^*+M_{01}=\rho\pi^*$);
\item $r(\one+x)-\pi^*\ge\frac{x_1}{1+x_1}(r(x)-\pi^*)$, because $r(\one)=1>\pi^*$.
\end{itemize}

(f) \emph{The future value is tilted.} Truncate the series for $\mathcal V(s)$: set $W(s+n)=\one$ and $W(j-1)=\one+M(\hat g(j)\circ W(j))$. By (d) and (e), each step keeps $r\ge\pi^*$, and $W(s)\to\mathcal V(s)$ as $n\to\infty$. Hence $D(s):=r(\mathcal V(s))-\pi^*\ge0$ for all $s$. With $y=M(\hat g(s)\circ\mathcal V(s))$ and $r'=r(\hat g(s)\circ\mathcal V(s))$, (e) gives
\[
D(s-1)\ \ge\ \frac{\lambda_2}{\rho}\,\theta(s)\Bigl[D(s)+r(\mathcal V(s))\Bigl(\frac{\hat g_0(s)}{\hat g_1(s)}-1\Bigr)\Bigr],\qquad \theta(s)=\frac{\rho}{M_{10}r'+M_{11}}\cdot\frac{y_1}{1+y_1}>0 .
\]
So $D(s-1)>0$ for every $s$, and $D(s-1)\ge(\lambda_2/\rho)\theta(s)D(s)$. Moreover $\theta(s)\le1$, because $r'\ge r(\mathcal V(s))\ge\pi^*$ by (d), so that $M_{10}r'+M_{11}\ge\rho$.

(g) \emph{Rates.} Write $\mathcal V(s)=Y_1(s)\psi+Y_2(s)\varphi$. Summing \eqref{eq:modeid} in the limit from $s=0$ downward shows that, as $s\to-\infty$, $\rho^sY_1(s)\to\hat Y_1=\xi\bar b/\tau>0$ and $\lambda_2^sY_2(s)\to\hat Y_2$. Hence:
\begin{itemize}
\item $D(s)=O((\lambda_2/\rho)^{-s})$;
\item $1-\hat g(s)=O(\rho^s)$ and $1/(1+y_1)=O(\rho^s)$;
\item so $|1-\theta(s)|$ is summable over $s\le0$, and $\theta^*:=\prod_{j\le s_0}\theta(j)>0$ for $s_0$ negative enough.
\end{itemize}

(h) \emph{Conclusion.} Iterating (f) gives, for $s\le s_0$, since every $\theta(j)\le1$,
\[
(\lambda_2/\rho)^sD(s)\ \ge\ \prod_{j=s+1}^{s_0}\theta(j)\,(\lambda_2/\rho)^{s_0}D(s_0)\ \ge\ \theta^*(\lambda_2/\rho)^{s_0}D(s_0)\ >\ 0 .
\]
 By (g), $(\lambda_2/\rho)^sD(s)\to(\hat Y_2/\hat Y_1)(\varphi_0\psi_1-\varphi_1\psi_0)/\psi_1^2$. Hence $\hat Y_2(\varphi_0\psi_1-\varphi_1\psi_0)>0$, and
\[
\vartheta(\tau)\bigl(\varphi_0/\psi_0-\varphi_1/\psi_1\bigr)=\bar b^{-\alpha}\tau^\alpha\hat Y_2(\varphi_0\psi_1-\varphi_1\psi_0)/(\xi\psi_0\psi_1)>0 .
\]
Since $\vartheta$ is continuous and periodic, this quantity is bounded below by some $2\kappa>0$. Finally, with two communities $r(N)=0$ in \cref{prop:tilt}, so
\[
\frac{v_0/v_1}{\psi_0/\psi_1}=\frac{1+c\varphi_0/\psi_0}{1+c\varphi_1/\psi_1}=1+c(\varphi_0/\psi_0-\varphi_1/\psi_1)+O(c^2),
\]
which gives the bound.
\end{proof}

Seeds in the lower-degree community hold more of the giant than their growth weight predicts. The proof above has three ingredients. The higher-degree community is ahead along the whole saturation front. Consequently, at every depth the lower-degree community keeps a larger share of the vertices its cascade reaches. Finally, the ratio of future territories, propagated back through $M$, stays above $\psi_0/\psi_1$, and a strict gain at one depth survives back to the seed at exactly the rate $\lambda_2/\rho$, which is the order of the tilt. At finite $\varepsilon$, early collisions can reverse the sign for some seed directions when $\vartheta$ is small: this happens in 12 of 221 random networks at $\varepsilon=10^{-5}$, while the limit favours the lower-degree community in all 221.

\paragraph{More communities.} With $K\ge3$ communities the direction is determined under two order conditions. Assume the $\psi_k$ are distinct (ties are non-generic, and we do not treat them), and label communities so that $\psi_1<\dots<\psi_K$. Call a nonnegative matrix $A$ \emph{tail-monotone} if $\sum_{l\ge j}A_{kl}$ is nondecreasing in $k$ for every $j$, and let $\tilde P_{kl}=M_{kl}\psi_l/(\rho\psi_k)$. $\tilde P$ is a stochastic matrix (the Doob transform of $M$) with right eigenvectors $\varphi_i/\psi$.

\begin{theorem}[Direction of the tilt, any $K$]\label{thm:tiltsignK}
Assume the hypotheses of \cref{prop:tilt}, let the $\psi_k$ be distinct, and suppose
\begin{enumerate}[label=(H\arabic*)]
\item $M$ is tail-monotone, and
\item $\tilde P$ is tail-monotone (stochastically monotone).
\end{enumerate}
Then $\varphi/\psi$ is monotone and nonconstant. Normalised so that $\varphi/\psi$ is nonincreasing, $\vartheta(\tau)>0$ for every $\tau$. Hence $v_k(N)/(y\psi_k)=1+c(N)\varphi_k/\psi_k+o(c(N))$ with $c(N)>0$: to leading order, the slower a community grows, the more its seeds hold relative to their growth weight.
\end{theorem}

\begin{proof}[Proof of \cref{thm:tiltsignK}]
Let $f=\varphi/\psi$; we use the notation of the proofs of \cref{prop:tilt,thm:tiltsign}.

(a) \emph{Monotone eigenvector.} By (H2), $\tilde P$ maps nondecreasing vectors to nondecreasing vectors. The indicators $h_j=\one\{k\ge j\}$ span $\R^K$, so some $h_j$ has a nonzero coefficient $c_2$ on $f$ in the eigenbasis $\{\varphi_i/\psi\}$. Then
\[
(\rho/\lambda_2)^n\tilde P^n(h_j-c_1\one)=\sum_{i\ge2}(\lambda_i/\lambda_2)^nc_i\,\varphi_i/\psi\to c_2f,
\]
because $\lambda_2>|\lambda_i|$ for $i\ge3$. Each term on the left is nondecreasing, so $f$ is monotone. It is nonconstant because $\varphi$ is not proportional to $\psi$. Normalise $f$ to be nonincreasing.

(b) \emph{The front is ordered.} By (H1), $M$, and hence $F_0$, map nonnegative nondecreasing vectors to nondecreasing vectors. The starting point $\rho^{-L}\tau\psi$ is nondecreasing, so $a_\tau(s)$ and $u(s)$ are nondecreasing in $k$. As in the proof of \cref{thm:tiltsign}(d), $\hat g(s)$ is then nonincreasing in $k$.

(c) \emph{A cone.} Let $\mathcal C=\{x\ge0:\ x/\psi\text{ nonincreasing}\}$, a closed convex cone. It contains $\one$. It contains $g\circ x$ whenever $x\in\mathcal C$ and $g\ge0$ is nonincreasing. It contains $Mx$ whenever $x\in\mathcal C$, because $(Mx)/\psi=\rho \tilde P(x/\psi)$ and $\tilde P$ preserves nonincreasing vectors by (H2). Truncating the series for $\mathcal V(s)$, as in the proof of \cref{thm:tiltsign}(f), gives $\mathcal V(s)\in\mathcal C$ for all $s$.

(d) \emph{A positive functional.} Let $L(x)=\ell_2^\top x$ with $\ell_2=W\varphi/(\varphi^\top W\varphi)$. For $x\in\mathcal C$ with $z=x/\psi$,
\[
L(x)=\sum_{j<K}(z_j-z_{j+1})S_j,\qquad S_j=\frac{\sum_{k\le j}w_k\psi_k^2f_k}{\varphi^\top W\varphi},
\]
since $S_K\propto\psi^\top W\varphi=0$. Because $f$ is nonincreasing with $W$-weighted mean $0$, every $S_j\ge0$ and $S_1>0$. Hence $L\ge0$ on $\mathcal C$, and $\ell_2^\top\one=L(\one)\ge(1/\psi_1-1/\psi_2)S_1>0$.

(e) \emph{Recursion.} Let $Y_2(s)=L(\mathcal V(s))\ge0$. Since $\mathcal V(s-1)=\one+M(\hat g(s)\circ\mathcal V(s))$, and since $(\hat g-\hat g_K\one)\circ\mathcal V\in\mathcal C$,
\[
Y_2(s-1)=\ell_2^\top\one+\lambda_2L(\hat g(s)\circ\mathcal V(s))\ \ge\ \ell_2^\top\one+\lambda_2\hat g_K(s)Y_2(s).
\]
Iterating from $s_0$ gives $\lambda_2^sY_2(s)\ge\lambda_2^{s_0-1}\ell_2^\top\one\prod_{j=s+1}^{s_0}\hat g_K(j)$. Let $s\to-\infty$. Since $\sum_{j\le s_0}(1-\hat g_K(j))\le C\sum_{j\le s_0}\rho^j<\infty$, the product stays positive, so $\hat Y_2=\lim\lambda_2^sY_2(s)>0$. Therefore $\vartheta=\bar b^{-\alpha}\tau^\alpha\hat Y_2/\xi>0$, and the territory statement follows from \cref{prop:tilt}.
\end{proof}

Condition (H1) says that higher-$\psi$ communities have more contacts, leaning toward higher-$\psi$ communities; with two communities (H1) and (H2) hold automatically, so \cref{thm:tiltsign} is the case $K=2$. The proof above uses a cone argument. Monotonicity of $\tilde P$ makes $\varphi/\psi$ monotone, by power iteration on indicator functions. (H1) orders the saturation front and hence the keep factors. Together they keep the rescaled future territories in the cone $\{x\ge0:\ x/\psi\text{ nonincreasing}\}$, on which the second-mode functional $\ell_2^\top x$ is nonnegative.

The conditions are restrictive. Among 2{,}172 random networks with $\lambda_2>1$ dominant, 107 satisfy both (105 of 1{,}020 with $K=3$; 2 of 1{,}152 with $K=4$). Among 100 village cases with three or four caste groups at $p\in\{0.2,0.3\}$, 26 satisfy both. We conjecture that monotonicity of $\varphi/\psi$ alone suffices.

\begin{conjecture}[Tilt direction without order conditions]\label{conj:tilt}
Under the hypotheses of \cref{prop:tilt}, if $\varphi/\psi$ is monotone and nonconstant, then, normalised so that $\varphi/\psi$ is nonincreasing, $\vartheta(\tau)>0$ for every $\tau$.
\end{conjecture}

The evidence is as follows. In an adversarial search over 40{,}000 random networks with three or four communities, 2{,}496 had $\lambda_2>1$ dominant and $\varphi/\psi$ monotone, and the tilt decreased with $\psi$ in every one; so did all 335 such cases among the earlier random and village networks. Part of the proof survives without (H1) and (H2): monotonicity of $\varphi/\psi$ alone gives $\ell_2^\top\one>0$, the source term of the recursion behind the theorem. The step-by-step invariant used in the proof does not survive, however. In 34 of the 2{,}496 networks, the keep factors along the saturation front are negatively correlated with $\varphi/\psi$ at some depth, yet the tilt still has the predicted sign. A proof of the conjecture must therefore sum over the whole front. An adversarial search (300 local optimisations over weights, kernels and $\rho$) also found no counterexample: the normalised tilt never fell below $2\times10^{-3}$. Numerically, the conjecture reduces to two properties of the saturation front, both of which held in every case: after saturation, the future territory per unit of growth weight is positively correlated with $\varphi/\psi$; and this correlation only grows as one moves back from the front toward the seed. When $\varphi/\psi$ is not monotone, the tilt cannot be monotone in $\psi$. Even then the slowest community gains relative to the fastest in 98\% of random networks and 93\% of village cases.

Intuitively, the higher-degree community saturates first in the race for the giant, while a seed elsewhere first grows inside its own community and keeps more of it before the global front arrives. Seeding $k^*$ more heavily raises $\psi^\top N$ and so tilts the contest further away from $k^*$, a force toward spreading out. The tilt also grows as cross links weaken. With $w=(0.4,0.6)$, $c_{00}=10$, $c_{11}=8$, $\rho=2$ and $\varepsilon=10^{-6}$, lowering $c_{01}$ from 2 to 0.05 raises $\vartheta$ from 0.98 to 20 (computed from the limit formula, with $\one^\top\psi=1$ and $\max_k|\varphi_k|=1$; here $\vartheta$ is constant in $\tau$ to three digits). At $\varepsilon=10^{-6}$ the ratio of territories $v_0/v_1$ is then between 1.5 and 16 times $\psi_0/\psi_1$, over the seed directions $\nu_0\in\{0,\frac14,\frac12,\frac34,1\}$ (12 times at $\nu_0=\frac14$), against $1.00$ times at $c_{01}=2$. When the tilt is this large the $o(1)$ term of \cref{prop:tilt} is not small: it depends on the seed direction, and the measured $\vartheta$ at $\varepsilon=10^{-6}$ ranges from 1.1 to 21.

\paragraph{Separate contests.} The limit of vanishing cross links is a different game.

\begin{lemma}[Block-separable networks]\label{lem:sep}
If $c_{kl}=0$ for all $k\ne l$, then on every finite network $\E U_A=\sum_kA_k\,\E[R_k(N_k)]/N_k$, where $R_k(N_k)$ is the reach of $N_k$ uniformly random seeds in community $k$ alone.
\end{lemma}

\begin{proof}[Proof of \cref{lem:sep}]
With no cross links the communities are independent random graphs, and seeds in community $k$ compete only with seeds in $k$. Within $k$ the seeds are exchangeable, so each has expected territory $\E R_k(N_k)/N_k$, as in \citet{KR_companion_A}. \Cref{lem:decomp} gives the result.
\end{proof}

The game is then $K$ separate Tullock contests linked only by the budgets: a lottery Colonel Blotto game \citep{Friedman_1958}. With few seeds in a community that is viral on its own, its prize tends to $P_k=w_k\zeta_k^{\mathrm{own}}$, the giant component of community $k$ alone.

\begin{proposition}[Lottery Blotto]\label{prop:blotto}
Let $u_A=\sum_kP_k\,a_k/(a_k+b_k)$ with $P_k>0$, $a\in\simplex(\sigma_A)$, $b\in\simplex(\sigma_B)$, and any rule for splitting a prize that neither party contests. The unique equilibrium is $a=\sigma_AP/\one^\top P$, $b=\sigma_BP/\one^\top P$.
\end{proposition}

\begin{proof}[Proof of \cref{prop:blotto}]
Each term $a_k/(a_k+b_k)$ is concave in $a_k$ when $b_k>0$.
\begin{itemize}
\item If $a_k=b_k=0$ for some $k$, the uncontested prize gives at least one party at most half of $P_k$, whatever the splitting rule; that party gains at least $P_k/2$ by moving an arbitrarily small amount into $k$, at an arbitrarily small cost elsewhere. So this is not an equilibrium.
\item If $a_k=0<b_k$, $B$'s marginal payoff in $k$ is $P_ka_k/(a_k+b_k)^2=0$. Its marginal payoff in a community where $A$ seeds is positive, and $b_k>0$ requires the marginal payoff in $k$ to be maximal. This is a contradiction, so all $a_k,b_k>0$.
\end{itemize}
The first-order conditions are then $P_kb_k/N_k^2=\lambda_A$ and $P_ka_k/N_k^2=\lambda_B$ for every $k$. So $a_k/b_k=\lambda_B/\lambda_A$ is constant, hence $a=(\sigma_A/\sigma_B)\,b$ and $b_k\propto P_k$. By concavity this profile is an equilibrium.
\end{proof}

This is the solution of Model~I of \citet{Friedman_1958}, who studied the allocation of advertising budgets across market areas and obtained it as the pure minimax solution of the equivalent constant-sum game; the proof above adds uniqueness.

So the two orders of limits disagree. With few seeds and fixed cross links, every seed goes to the fastest-growing community (\cref{cor:viralseed}). With vanishing cross links and fixed seeds, both parties spread their seeds in proportion to the communities' own giants, whatever their budgets. Heuristically, the tilt $c(N)$ of \cref{prop:tilt} measures where a network lies between the two. We have no theorem connecting the two limits: \cref{lem:sep,prop:blotto} hold only at $c_{kl}=0$, where $M$ is reducible, and the $o(1)$ term of \cref{prop:tilt} is not uniform as cross links vanish (see the example below \cref{conj:tilt}). A crossover result, giving the scale of the cross links relative to $\varepsilon$ at which one regime gives way to the other, is open. \Cref{sec:villages} shows that the Indian village networks lie much closer to separate contests.

\section{Convexity and the exact game}\label{sec:lam2}

This section links the curvature of territories to the curvature of each party's payoff, first in general and then for small budgets in the viral regime.

\paragraph{Away from symmetric profiles.} Concavity of total reach also controls a party's own curvature, and the sign of the cross effect, at asymmetric profiles. The key is that both are affine in the party's own seeds. Throughout, a party's \emph{own curvature} at a profile is the second derivative of its payoff along a reallocation $z\in\Zs$ of its own seeds, and choices are \emph{strategic complements} (\emph{substitutes}) there if the cross-partial along a common reallocation, $\partial^2u_A(a+tz,b+sz)/\partial t\,\partial s$, is positive (negative). With two communities $\Zs$ is one-dimensional and this is the usual notion; with three or more it is a directional notion, weaker than supermodularity.

\begin{lemma}[Curvature is affine in own seeds]\label{lem:affine}
Fix total seeding $N$, a common reallocation $z\in\Zs$ and a split $0\le a\le N$, $b=N-a$. Let $\lambda=z^\top Dv(N)z$ and $\gamma_k=z^\top\nabla^2v_k(N)z$. Then
\[
\frac{\partial^2u_A(a+tz,b)}{\partial t^2}=2\lambda+\sum_ka_k\gamma_k,\qquad \frac{\partial^2u_A(a+tz,b+sz)}{\partial t\,\partial s}=\lambda+\sum_ka_k\gamma_k .
\]
At $a=N$ the first equals $z^\top\nabla^2R\,z$; at $a=N/2$ the second equals $\frac12z^\top\nabla^2R\,z$.
\end{lemma}

Call territories \emph{convex along reallocations} at $N$ if $\gamma_k\ge0$ for every $k$. In the leading-order lottery this holds exactly, since $v_k\propto\psi_k/\psi^\top N$.

\begin{proposition}[Favourites and underdogs in the exact game]\label{prop:exactfav}
Let $K=2$ and $c_{01}\le\min(c_{00},c_{11})$, and suppose territories are convex along reallocations at $N$. Then, at every split $(a,N-a)$ of $N$:
\begin{enumerate}[label=(\roman*)]
\item each party's own curvature along every reallocation is nonpositive;
\item a party holding at most half of the seeds in each community ($a\le N/2$) sees strategic substitutes there;
\item complements can arise only for a party holding more than half of the seeds in some community.
\end{enumerate}
If territories are convex along reallocations at every $N$ in the range of total seeding, (i) makes each party's payoff concave in its own allocation.
\end{proposition}

\begin{proof}[Proof of \cref{lem:affine,prop:exactfav}]
By \cref{lem:decomp}, $u_A=a^\top v(N)$ with $N=a+b$. Differentiating twice along $(a+tz,b+sz)$ gives the two formulas. At $a=N$, $2\lambda+N^\top(\gamma_k)_k=z^\top\nabla^2R\,z$ because $R=N^\top v$. At $a=N/2$, \cref{lem:symR} gives the second value.

For \cref{prop:exactfav}, note that if every $\gamma_k\ge0$, both curvatures are nondecreasing in each $a_k$. Hence the own curvature is at most its value at $a=N$, which is $z^\top\nabla^2R\,z\le0$ by \cref{thm:Rconcave}; this is (i). If $a\le N/2$, the cross curvature is at most its value at $N/2$, which is $\frac12z^\top\nabla^2R\,z\le0$; this is (ii). Part (iii) is the contrapositive of (ii).
\end{proof}

This is the exact-game counterpart of \cref{prop:lotterycross}, which concerned only the leading-order lottery. Convexity of territories is the one ingredient we have not proved.

\begin{conjecture}[Territory convexity]\label{conj:TC}
Let $K=2$ and $c_{01}\le\min(c_{00},c_{11})$. Then, below and above the threshold and at every $N\ne0$ with $q<\one$, each $v_k$ is convex along reallocations: $z^\top\nabla^2v_k(N)\,z\ge0$ for $z\in\Zs$.
\end{conjecture}

For small budgets in the viral regime \cref{thm:smallC2b} proves it at every profile, including those that leave a community unseeded: with $K=2$ the limit $2\xi\psi_k(\psi^\top z)^2/(\psi^\top\nu)^3$ is strictly positive. It held in every case we computed for networks with $c_{kl}\le c_{kk}$: 4{,}000 two-community cases at densities $10^{-3}$ to $0.2$ in both regimes, and 507 cases with two or three communities and random reallocations. In the same computations the ``law of demand'' $\lambda\le0$ also always held. Without the condition $c_{kl}\le c_{kk}$, convexity fails in 9--40\% of cases.

\paragraph{Small budgets: convexity holds, and the exact game inherits the lottery's curvature.} For small budgets in the viral regime the convexity hypothesis can be removed. The tool is a representation of territories that extends to complex seed densities.

\begin{theorem}[Small budgets: second-order lottery]\label{thm:smallC2}
Assume $\rho>1$ and $M$ primitive, and fix $c>0$. Uniformly over seed directions $\nu$ with $\one^\top\nu=1$ and $\nu_k\ge c$ for all $k$, and over reallocations $z$ with $\|z\|_\infty\le1$, as $\varepsilon\to0$,
\[
\varepsilon^2\,z^\top\nabla v_k(\varepsilon\nu)\to-\frac{\xi\psi_k\,\psi^\top z}{(\psi^\top\nu)^2},\qquad
\varepsilon^3\,z^\top\nabla^2v_k(\varepsilon\nu)\,z\to\frac{2\xi\psi_k\,(\psi^\top z)^2}{(\psi^\top\nu)^3}.
\]
\end{theorem}

\begin{proof}[Proof of \cref{thm:smallC2}]
\emph{Analytic extension.} Each summand in \cref{lem:protect} is a polynomial in $q$. If $q$ is complex and $|1-q_l|\le1-q'_l$ for a real $q'\in[0,1)^K$ with $q'\ne0$, then the series is dominated termwise by the real series at $q'$, which converges. So $v_k$ is analytic on that region and satisfies $|v_k(q)|\le v_k(q')$.

\emph{Normal family.} Fix $\nu$ with $\nu_k\ge c$ and a reallocation $z$ with $\|z\|_\infty\le1$, and set
\[
\Phi_\varepsilon(s)=\varepsilon\,v_k\bigl(\varepsilon(\nu+sz)\bigr),\qquad s\in\mathbb C,\ |s|<c/2 .
\]
Write $\hat q=W^{-1}\nu$ and $\hat\delta=W^{-1}z$. Then $|s\hat\delta_l|\le\hat q_l/2$, so $|1-\varepsilon\hat q_l-\varepsilon s\hat\delta_l|\le1-\varepsilon\hat q_l/2$. Hence $|\Phi_\varepsilon(s)|\le\varepsilon v_k(\varepsilon\nu/2)$, which is bounded uniformly in small $\varepsilon$ by \cref{thm:V}. So $\{\Phi_\varepsilon\}$ is a uniformly bounded family of analytic functions on the disc.

\emph{Limit.} For real $s\in(-c/2,c/2)$, \cref{thm:V} gives $\Phi_\varepsilon(s)\to L(s):=\xi\psi_k/\psi^\top(\nu+sz)$. This uses that $\one^\top(\nu+sz)=1$, and the convergence is uniform in $s$. The function $L$ is analytic on the disc, because $|\psi^\top(\nu+sz)|\ge\psi^\top\nu-\frac c2\one^\top\psi>0$. By Montel's theorem every sequence $\varepsilon_n\to0$ has a subsequence along which $\Phi_{\varepsilon_n}$ converges locally uniformly to an analytic function. That function equals $L$ on the real segment, hence on the disc. So $\Phi_\varepsilon\to L$ locally uniformly, and by Weierstrass's theorem $\Phi_\varepsilon^{(j)}(0)\to L^{(j)}(0)$ for $j=1,2$.

\emph{Conclusion.} Since $\Phi_\varepsilon^{(j)}(0)=\varepsilon^{1+j}\,(z^\top\nabla)^jv_k(\varepsilon\nu)$, this gives the two limits. Uniformity over $(\nu,z)$ follows by applying the same argument along sequences $(\varepsilon_n,\nu_n,z_n)$ with $(\nu_n,z_n)$ convergent, since $L$ depends continuously on $(\nu,z)$.
\end{proof}

\paragraph{Unseeded communities.} \Cref{thm:smallC2} needs room around $\nu$ in every coordinate, so it says nothing at profiles that leave a community unseeded, which is where small-budget equilibria lie (\cref{cor:viralseed}). The territory series, however, makes sense for slightly \emph{negative} densities, and that restores the room. Write $F_k(q)$ for the series of \cref{def:v}, with $q$ allowed to be complex and $\phi(a,s)=(e^{-a}-e^{-s})/(s-a)$ read as the entire function it is, and $\Delta=\{\nu\ge0:\one^\top\nu=1\}$. Then $F(q)=v(q)$ for $q\in[0,1]^K$. Since $M=pCW$ with $C$ symmetric, $WM=M^\top W$, so the left Perron vector is $\ell=W\psi/(\psi^\top W\psi)$.

\begin{lemma}[Slightly negative and complex densities]\label{lem:negdens}
Assume $\rho>1$ and $M$ primitive. 
There are $r>0$, $\varepsilon_0>0$ and $C$ such that for every $\varepsilon\in(0,\varepsilon_0)$ and every complex $\mu$ with $\one^\top\mu=1$ and $\|\mu-\nu\|_\infty\le r$ for some $\nu\in\simplex$, the series $F(\varepsilon W^{-1}\mu)$ converges, is analytic in $\mu$, and satisfies $|F_k(\varepsilon W^{-1}\mu)|\le C/\varepsilon$.
\end{lemma}

\begin{proof}[Proof of \cref{lem:negdens}]
Write $q=\varepsilon W^{-1}\mu$, $q'=\varepsilon W^{-1}\nu\in[0,1)^K$, $f_q(x)=\one-(\one-q)\circ e^{-Mx}$, and $A(t)$, $A'(t)$ for the trajectories of $f_q$ and $f_{q'}$ from $A(-1)=0$. Let $\|x\|_\psi=\max_k|x_k|/\psi_k$, so that $\|Mx\|_\psi\le\rho\|x\|_\psi$. Constants $C,c$ depend only on the parameters $(w,C,p)$ and may change from line to line. Fix $\varsigma\in(0,1)$, to be chosen small, and let $t_0=\lfloor\log_\rho(\varsigma/\varepsilon)\rfloor$. The constants are chosen in this order: $\varsigma$ and $\delta$ (Steps 1, 5 and 6), then $S$ and $C'$ (Steps 3 and 5), then $r$ and $\varepsilon_0$ (Steps 4 and 5, with $\varepsilon_0\le c\delta$). Since $t_0\le C\log(1/\varepsilon)$, factors $(1+C\varepsilon)^{t_0+S}$ are at most 2 for small $\varepsilon$, and we absorb them into constants.

\emph{Step 1 (early phase).} Since $|1-e^{-y}|\le|y|e^{|y|}$, $\|A(t)\|_\psi\le C\varepsilon+\rho(1+C\varepsilon)e^{C\|A(t-1)\|_\psi}\|A(t-1)\|_\psi$, We show by induction that $\|A(t)\|_\psi\le K\varepsilon\rho^t$ for $t\le t_0$, with $K=4C\rho/(\rho-1)$. Let $b_t=\|A(t)\|_\psi/(\varepsilon\rho^t)$, so $b_{-1}=0$. If $b_s\le K$ for $s<t$, then $b_t\le C\rho^{-t}+(1+C\varepsilon)e^{CK\varepsilon\rho^{t-1}}b_{t-1}$, and unrolling gives $b_t\le\Pi\sum_{j\ge0}C\rho^{-j}=\Pi\,C\rho/(\rho-1)$, where $\Pi=(1+C\varepsilon)^{t_0+1}\exp\bigl(CK\sum_{s<t_0}\varepsilon\rho^s\bigr)\le(1+C\varepsilon)^{t_0+1}e^{CK\varsigma/(\rho-1)}$. Choose $\varsigma$ small given $K$ so that the exponential is at most 2. Since $(1+C\varepsilon)^{t_0+1}\le2$, both factors of $\Pi$ are at most 2, so $\Pi\le4$ and $b_t\le4C\rho/(\rho-1)=K$, which closes the induction. The same holds for $A'$. For the difference $D_t=A(t)-A'(t)$,
\[
f_q(x)-f_{q'}(x')=(q-q')\circ e^{-Mx}+(\one-q')\circ\bigl(e^{-Mx'}-e^{-Mx}\bigr),
\]
so $\|D_t\|_\psi\le C\varepsilon r+\rho(1+C\varepsilon\rho^t)\|D_{t-1}\|_\psi$, and $\|D_{t_0}\|_\psi\le C\varepsilon r\rho^{t_0}\le Cr\varsigma$. For the real trajectory, $1-e^{-y}\ge y-y^2/2$ gives $A'(t)\ge q'+(1-C\varepsilon\rho^t)MA'(t-1)$, hence $A'(t_0)\ge c\sum_{j\le t_0}M^jq'\ge c\,\varepsilon\rho^{t_0}(\ell^\top q')\psi\ge c\varsigma\psi$, using $M^j\ge\frac12\rho^j\psi\ell^\top$ entrywise for $j\ge j_0$ (primitivity) and $t_0\ge j_0$ for small $\varepsilon$, and $\ell^\top q'=\varepsilon\psi^\top\nu/(\psi^\top W\psi)\ge c\varepsilon$.

\emph{Step 2 (keep factors in the early phase).} $|\phi(a,s)|\le e^{\max(|a|,|s|)}$, and for $m\le t_0+1$ the arguments are at most $C\varepsilon\rho^m$. So $|g_t(m)|\le(1+C\varepsilon)e^{C\varepsilon\rho^m}$, $\prod_{m\le t_0+1}\max_t|g_t(m)|\le e^{C\varsigma}$, and entrywise $|(MG_1)\cdots(MG_d)\one|\le e^{C\varsigma}M^d\one$ for $d\le t_0+1$. The head of the series, $d\le t_0+1$, is therefore at most $C\rho^{t_0}\le C\varsigma/\varepsilon$.

\emph{Step 3 (saturation of the real trajectory).} Let $f_0(x)=\one-e^{-Mx}$. It has exactly one fixed point $x\in(0,1]^K$, namely $\zeta$ (positive by \cref{lem:Vgiant}). Indeed, let $x,y$ be positive fixed points and $\tau=\max\{t\le1:tx\le y\}>0$. If $\tau<1$, strict concavity of $t\mapsto1-e^{-t(Mx)_k}$ (note $Mx>0$ by irreducibility) gives $y=f_0(y)\ge f_0(\tau x)>\tau f_0(x)=\tau x$ componentwise, so $\tau$ was not maximal. Hence $x\le y$, and by symmetry $x=y$. Since $f_0(c\varsigma\psi)\ge c\varsigma\psi$ for small $\varsigma$ (as $\rho>1$) and $f_0$ is increasing, the iterates $f_0^{j}(c\varsigma\psi)$ increase to a positive fixed point, that is, to $\zeta$. Fix $\delta>0$ and let $S=S(\varsigma,\delta)$ be such that $f_0^S(c\varsigma\psi)\ge\zeta-\delta\one$. Since $f_{q'}\ge f_0$, both are increasing and $A'(t_0)\ge c\varsigma\psi$, $A'(t_0+S)\ge\zeta-\delta\one$. Also $A'(t)\le\pi(q')$ for every $t$, since the iterates increase. In particular $\pi(q')\ge\zeta-\delta\one$, and $w^\top(\pi(q')-\zeta)\to0$ as $\varepsilon\to0$ by \cref{lem:Vgiant}; since $w>0$, $\pi(q')\le\zeta+C\delta\one$ for small $\varepsilon$.

\emph{Step 4 (the complex trajectory follows).} On $\{\|x\|_\infty\le2\}$, the maps $f_q$ are Lipschitz with a common constant $L$, and $\|f_q-f_{q'}\|\le C\varepsilon r$. Hence $\|D_{t_0+j}\|_\infty\le L^j(Cr\varsigma+C\varepsilon r j)$ for $j\le S$. Choose $r$ and $\varepsilon_0$ small after $\varsigma$ and $\delta$, so that $L^S(Cr\varsigma+C\varepsilon rS)\le\min(1,\delta)$. Since $A'(t)\in[0,1]^K$, this keeps $A(t)=A'(t)+D_t$ in $\{\|x\|_\infty\le2\}$ for $t\le t_0+S$, which the Lipschitz bound needs, and it gives $\|A(t_0+S)-\zeta\|_\infty\le C\delta$.

\emph{Step 5 (contraction).} Let $B=\diag(\one-\zeta)M$. From $ye^{-y}<1-e^{-y}$ for $y>0$, $B\zeta=e^{-M\zeta}\circ M\zeta<\one-e^{-M\zeta}=\zeta$. So in the norm $\|x\|_\star=\max_k|x_k|/\zeta_k$, $\|B\|_\star<1$, and $\rho(B)<1$. The derivative of $f_q$ at $x$ is $\diag\bigl((\one-q)\circ e^{-Mx}\bigr)M$, which is within $C(\delta+\varepsilon)$ of $B$ for $\|x-\zeta\|\le C'\delta$. Since $\|f_q(\zeta)-\zeta\|\le C\varepsilon$, for small $\delta$ and $\varepsilon$ the map $f_q$ is a contraction of the $\|\cdot\|_\star$-ball of radius $C'\delta$ around $\zeta$, with $C'$ chosen larger than the constant of Step 4 divided by $\min\zeta$, into itself. So $A(t)$ converges geometrically for $t\ge t_0+S$, and $\|A(t)-A(t-1)\|\le C\kappa_0^{t-t_0-S}\delta$ with $\kappa_0<1$. For complex $x,y$ in the ball, which is convex, $f_q(x)-f_q(y)=\int_0^1Df_q\bigl(y+\theta(x-y)\bigr)(x-y)\,d\theta$, and entrywise $|Df_q(z)|\le B+C(\delta+\varepsilon)M$ there. Since $\|\cdot\|_\star$ is a monotone weighted max-norm, $\|f_q(x)-f_q(y)\|_\star\le(\|B\|_\star+C(\delta+\varepsilon))\|x-y\|_\star$, which gives the contraction.

\emph{Step 6 (keep factors in the tail).} For $m\ge t_0+S+2$, $a(m)$ and $s(m)$ are within $C\delta$ of $M\zeta$, and $e^{-(M\zeta)_t}=1-\zeta_t$. So $G_m=\diag(\one-\zeta)+O(\delta+\varepsilon)$. Let $h=\diag(\one-\zeta)^{-1}\zeta>0$. Then $M\diag(\one-\zeta)h=M\zeta=\diag(\one-\zeta)^{-1}B\zeta<h$, so in the norm $\|x\|_\dagger=\max_k|x_k|/h_k$ we have $\|M\diag(\one-\zeta)\|_\dagger<1$, and hence $\|MG_m\|_\dagger\le\kappa<1$ for small $\delta,\varepsilon$. During the $S+1$ intermediate steps $\|G_m\|\le C$, because the arguments of $\phi$ are bounded.

\emph{Conclusion.} Every term of the series is analytic in $\mu$: $A(t)$ is a composition of entire maps, and $\phi$ is entire. The series is dominated by the head, at most $C\varsigma/\varepsilon$, plus $S+1$ intermediate terms, each at most $C^{S}\rho^{t_0}$, plus a geometric tail of ratio $\kappa$ starting from a term of size $C^S\rho^{t_0}$: in a tail term the late factors act on $\one$ first, so their product has $\|\cdot\|_\dagger$-norm at most $\kappa^{d-t_0-S-1}\|\one\|_\dagger$, and the earlier factors multiply it by at most $C^S\rho^{t_0}$ entrywise. Hence $|F_k|\le C/\varepsilon$, with convergence uniform on the region, and $F$ is analytic by Weierstrass's theorem.
\end{proof}

\begin{theorem}[Second-order lottery up to the boundary]\label{thm:smallC2b}
Assume $\rho>1$ and $M$ primitive. Uniformly over $\nu\in\simplex$ and $z\in\R^K$ with $\one^\top z=0$ and $\|z\|_\infty\le1$, as $\varepsilon\to0$,
\[
\varepsilon^2\,z^\top\nabla F_k(\varepsilon\nu)\to-\frac{\xi\psi_k\,\psi^\top z}{(\psi^\top\nu)^2},\qquad
\varepsilon^3\,z^\top\nabla^2F_k(\varepsilon\nu)\,z\to\frac{2\xi\psi_k\,(\psi^\top z)^2}{(\psi^\top\nu)^3},
\]
where $F$ is the analytic extension of \cref{lem:negdens}, written as a function of the density vector. Along every direction that keeps $\varepsilon(\nu+sz)$ in $\varepsilon\simplex$ for small $s\ge0$, these are the one-sided derivatives of $v$; at profiles that seed every community they are its derivatives.
\end{theorem}

\begin{proof}[Proof of \cref{thm:smallC2b}]
Let $H=\{\mu\in\mathbb C^K:\one^\top\mu=1\}$, a complex affine space of dimension $K-1$, and let $U\subset H$ be the set of $\mu$ with $\|\mu-\nu\|_\infty<r$ for some $\nu\in\simplex$, with $r$ as in \cref{lem:negdens}. $U$ is open in $H$, and it is connected, since it is a union of convex sets each of which meets the connected set $\simplex$. Shrink $r$ so that $r\,\one^\top\psi\le\frac12\min_k\psi_k$. Then $\Re\,\psi^\top\mu\ge\psi^\top\nu-r\,\one^\top\psi\ge\frac12\min_k\psi_k$ on $U$, so $L(\mu)=\xi\psi_k/\psi^\top\mu$ is analytic on $U$. Let $G_\varepsilon(\mu)=\varepsilon F_k(\varepsilon W^{-1}\mu)$. By \cref{lem:negdens} the family $\{G_\varepsilon\}_{\varepsilon<\varepsilon_0}$ is analytic and uniformly bounded on $U$. On $\simplex$, $G_\varepsilon=\varepsilon v_k(\varepsilon\nu)\to L$ uniformly by \cref{thm:V}, which is uniform over all allocations, including those that leave communities unseeded.

By Montel's theorem in several variables, every sequence $\varepsilon_n\to0$ has a subsequence along which $G_{\varepsilon_n}$ converges locally uniformly on $U$ to an analytic function $G$. Then $G=L$ on $\simplex$. The simplex is a subset of the real points of $H$ with nonempty interior in that real $(K-1)$-dimensional space, so $G-L$ and all its derivatives vanish at an interior point of $\simplex$; since $U$ is connected, $G=L$ on $U$. Hence the whole family converges: $G_\varepsilon\to L$ locally uniformly on $U$. The compact set $\{\mu\in H:\operatorname{dist}_\infty(\mu,\simplex)\le r/2\}$ lies in $U$, so the convergence is uniform there, and Cauchy's estimates give uniform convergence of the first and second derivatives of $s\mapsto G_\varepsilon(\nu+sz)$ at $s=0$, over $\nu\in\simplex$ and $\|z\|_\infty\le1$ with $\one^\top z=0$. These derivatives are $\varepsilon^2z^\top\nabla F_k(\varepsilon\nu)$ and $\varepsilon^3z^\top\nabla^2F_k(\varepsilon\nu)z$ in density coordinates, and those of $L$ are the stated limits. Finally $F=v$ at real densities in $[0,1]^K$, so along a direction that stays in the simplex the derivatives of $F$ are the one-sided derivatives of $v$.
\end{proof}

\Cref{thm:smallC2} is the special case of \cref{thm:smallC2b} at profiles that seed every community. We keep its proof because it needs only \cref{lem:protect}, not \cref{lem:negdens}. The two proofs use different representations of $v$: the proof of \cref{thm:smallC2} uses the protection-set series of \cref{lem:protect}, whose terms are dominated at complex densities; the proof of \cref{thm:smallC2b} uses the depth series $F$ of \cref{def:v}, controlled by \cref{lem:negdens}. Both agree with $v$ at real densities in $[0,1]^K$, which is all that the arguments use.

\begin{corollary}[The exact game with small budgets]\label{cor:smallexact}
Let $a=\varepsilon\alpha$ and $b=\varepsilon\alpha'$ with $\alpha+\alpha'=\nu\in\simplex$, and write $X=\psi^\top\alpha$, $Y=\psi^\top\alpha'$. Uniformly over profiles and feasible reallocations $z$, the exact own and cross curvatures of $u_A$, multiplied by $\varepsilon^2$, converge to those of the lottery game of \cref{prop:lotterycross}: $-2\xi(\psi^\top z)^2Y/(X+Y)^3$ and $\xi(\psi^\top z)^2(X-Y)/(X+Y)^3$. Now let $K=2$ and $\psi_0\ne\psi_1$, and label the communities so that $\psi_0>\psi_1$, so that $k^*=0$. (This is the opposite of the labelling in \cref{thm:tiltsign}, where community 1 has the higher degree and hence the larger $\psi$.) For all sufficiently small total budgets, at every profile:
\begin{enumerate}[label=(\roman*)]
\item $v_0>v_1$; the law of demand $\Lambda'<0$ holds, where $\Lambda=v_0-v_1$ and the derivative is along $e=(1,-1)$; and own-crowding holds strictly, that is, $v_0$ strictly decreases when seeds move from community 1 into community 0;
\item for any fixed $\tau>0$, a party with $X\ge(1+\tau)Y$ (the favourite) sees strategic complements, and one with $Y\ge(1+\tau)X$ (the underdog) sees strategic substitutes;
\item if $\sigma_A,\sigma_B\ge r_1T$ for a fixed $r_1>0$, each party's payoff is strictly concave in its own allocation on its whole strategy set.
\end{enumerate}
\end{corollary}

\begin{proof}[Proof of \cref{cor:smallexact}]
By \cref{lem:decomp}, $u_A=a^\top v(N)$. Differentiating along $(a+tz,b+sz)$ gives own curvature $2\,z^\top Dv\,z+\sum_ka_k\,z^\top\nabla^2v_k\,z$ and cross curvature $z^\top Dv\,z+\sum_ka_k\,z^\top\nabla^2v_k\,z$, where $Dv$ is the Jacobian of $v$. By \cref{thm:smallC2b}, $\varepsilon^2z^\top Dv\,z\to-\xi(\psi^\top z)^2/(X+Y)^2$ and $\varepsilon^2\sum_ka_kz^\top\nabla^2v_kz\to2\xi X(\psi^\top z)^2/(X+Y)^3$; adding gives the limits. With $K=2$ and $e=(1,-1)$, $\psi^\top e=\psi_0-\psi_1>0$.
\begin{itemize}
\item (i) By \cref{thm:V}, $\varepsilon(v_0-v_1)\to\xi(\psi_0-\psi_1)/\psi^\top\nu$, which is bounded below. With $\Lambda=v_0-v_1$ and $\Lambda'=e^\top\nabla\Lambda$, $\varepsilon^2\Lambda'=\varepsilon^2(e^\top\nabla v_0-e^\top\nabla v_1)\to-\xi(\psi_0-\psi_1)^2/(\psi^\top\nu)^2$, and $\varepsilon^2e^\top\nabla v_0\to-\xi\psi_0(\psi_0-\psi_1)/(\psi^\top\nu)^2<0$.
\item (ii) is the sign of the cross-curvature limit, which is bounded away from zero on the stated sets.
\item (iii) Under the budget condition, $Y\ge r_1\min_k\psi_k$ and $X+Y\le\max_k\psi_k$, so the own-curvature limit is bounded away from zero over the whole strategy set. For small budgets each payoff is therefore strictly concave in the party's own allocation.
\end{itemize}
At profiles with an unseeded community the same argument applies to one-sided derivatives.
\end{proof}

The first-derivative limits give more than \cref{cor:viralseed}: for small budgets, seeding $k^*$ is strictly dominant.

\begin{corollary}[Small budgets: seeding $k^*$ is strictly dominant]\label{cor:dominant}
Assume $\rho>1$ and $M$ primitive, let $k^*$ be the unique maximiser of $\psi_k$, and fix $r_1>0$. There is $T_0>0$ such that, whenever $T\le T_0$ and $\sigma_A,\sigma_B\ge r_1T$, putting all of one's seeds in $k^*$ is a strictly dominant strategy for each party: against every allocation of the rival it gives a strictly higher payoff than every other allocation. The game then has a unique equilibrium, in which both parties put all their seeds in $k^*$.
\end{corollary}

\begin{proof}[Proof of \cref{cor:dominant}]
Take $T<\min_kw_k$, write $\varepsilon=T$, $a=\varepsilon\alpha$, $b=\varepsilon\alpha'$, and let $a\ne\sigma_Ae_{k^*}$. For $t\in[0,1]$ let $a_t=(1-t)a+t\sigma_Ae_{k^*}$, $N_t=a_t+b=\varepsilon\nu_t$ with $\nu_t\in\simplex$, $X_t=\psi^\top\alpha_t$ and $Y=\psi^\top\alpha'$. By \cref{lem:decomp}, $u_A=a^\top v(N)$, so
\[
\frac{d}{dt}u_A(a_t,b)=\sum_{k\ne k^*}a_k\,h_k(t),\qquad h_k(t)=z_k^\top v(N_t)+a_t^\top Dv(N_t)\,z_k,\quad z_k=e_{k^*}-e_k,
\]
where along the segment the derivatives are those of $v$ (one-sided at $t=0$ if $a$ leaves $k^*$ unseeded, which does not affect the argument). By \cref{thm:V} and \cref{thm:smallC2b}, applied with $z=z_k$,
\[
\varepsilon\,h_k(t)\to\frac{\xi\,\psi^\top z_k}{X_t+Y}-\frac{\xi X_t\,\psi^\top z_k}{(X_t+Y)^2}=\frac{\xi\,(\psi_{k^*}-\psi_k)\,Y}{(X_t+Y)^2}
\]
uniformly over profiles, $t$ and $k$. Let $g=\psi_{k^*}-\max_{k\ne k^*}\psi_k>0$. Since $Y\ge r_1\min_l\psi_l$ and $X_t+Y=\psi^\top\nu_t\le\max_l\psi_l$, the limit is at least $\xi g\,r_1\min_l\psi_l/(\max_l\psi_l)^2>0$. So for small $T$, $h_k(t)>0$ for every $k\ne k^*$, every $t$ and every profile, and since $a_k>0$ for some $k\ne k^*$, $u_A(a_t,b)$ is strictly increasing in $t$. Hence $u_A(\sigma_Ae_{k^*},b)>u_A(a,b)$. The same holds for $B$, and a game in which each player has a strictly dominant strategy has exactly one equilibrium.
\end{proof}

So at small budgets best responses do not move: each party seeds $k^*$ whatever the rival does. The curvature statements of \cref{cor:smallexact} therefore describe the shape of the payoffs, not behaviour; at small budgets complements and substitutes change no best response, and the result applies for every $K$ with a unique $k^*$. Curvature matters where the dominance gap of order $g/T$ is small: at moderate budgets (\cref{sec:moderate}) and near ties in growth weights, which we treat next. With two communities and $c_{01}\le\min(c_{00},c_{11})$, \cref{cor:smallexact} and \cref{thm:Rconcave} also supply the hypotheses of the two-community over-targeting and size theorems of \citet{KR_companion_A} for small budgets above the threshold. There \cref{cor:dominant} makes them immediate: both parties are at the corner, so $k^*$ is over-targeted relative to a planner whose target differs (\cref{cor:rent}), and the size comparison holds with equality.

\paragraph{Ties in growth weights.} \Cref{cor:dominant} needs a unique $k^*$. When the maximum of $\psi$ is attained in several communities, the lottery cannot separate them, and the tilt, the largest next-order term, decides. In this paragraph we label the eigenvalues so that $|\lambda_2|>|\lambda_i|$ for $i\ge3$; when $\lambda_2<0$ this departs from the ordering by value. We assume $\rho>1$, $M$ primitive, $\lambda_2$ simple and $|\lambda_2|>1$, write $\alpha=\log|\lambda_2|/\log\rho\in(0,1)$, $\varphi$ for the eigenvector of $\lambda_2$, and $\Theta(x)=\vartheta_2(\bar b\,x)$ with $\vartheta_2$ and $\bar b$ as in \cref{thm:spectral,prop:tilt}. $\Theta$ is continuous on $(0,\infty)$ and $\Theta(\rho x)=(\operatorname{sgn}\lambda_2)\Theta(x)$.

\begin{lemma}[Tilted lottery payoffs]\label{lem:tiltpay}
Write $s=\psi^\top(a+b)$. Uniformly over profiles with total budget $T=\one^\top(a+b)\to0$,
\[
u_A(a,b)=\xi\Bigl[\frac{\psi^\top a}{s}+\Theta(s)\,s^{-1-\alpha}\bigl(\varphi^\top a\,\psi^\top b-\psi^\top a\,\varphi^\top b\bigr)\Bigr]+o(T^{1-\alpha}).
\]
\end{lemma}

The second term is a zero-sum transfer of order $T^{1-\alpha}$ that vanishes when $a\propto b$; the lemma makes the payoff form in \cref{prop:tilt} explicit and extends it to $\lambda_2<-1$.

\begin{proof}[Proof of \cref{lem:tiltpay}]
Let $N=a+b$. By \cref{thm:spectral}, $v(N)=y[\psi+c\varphi+r]$ with $c=s^{1-\alpha}(\Theta(s)+o(1))$ and $\|r\|=o(s^{1-\alpha})$: the terms of the other eigenvalues of modulus above 1 are $O(s^{1-\alpha_i})$ with $\alpha_i<\alpha$, and the remainder $O(\varepsilon(1+t))$ is $o(s^{1-\alpha})$ because $\alpha>0$, $s\asymp T$ and $t\asymp\log(1/T)$. By \cref{lem:decomp}, $u_A=a^\top v$ and $R(N)=N^\top v$, so the factor $y$ cancels:
\[
\frac{u_A}{R}=\frac{\psi^\top a+c\,\varphi^\top a+a^\top r}{s+c\,\varphi^\top N+N^\top r}.
\]
Let $x=\psi^\top a/s\in[0,1]$. Since $\|a\|,\|N\|\le CT$, $s\ge\min_k\psi_k\,T$ and $c=O(T^{1-\alpha})$, expanding the quotient gives $u_A/R=x+c(\varphi^\top a-x\varphi^\top N)/s+o(T^{1-\alpha})$, and $c(\varphi^\top a-x\varphi^\top N)/s=c(\varphi^\top a\,\psi^\top b-\psi^\top a\,\varphi^\top b)/s^2$ because $N=a+b$. The bracket is $O(T^2)$, so replacing $c$ by $s^{1-\alpha}\Theta(s)$ costs $o(T^{1-\alpha})$. Finally $R=\xi+O(T)$ by \cref{prop:Vtotal} and $u_A/R$ is bounded, so $u_A=\xi\,u_A/R+O(T)$, and $O(T)=o(T^{1-\alpha})$.
\end{proof}

The tilt cannot separate communities that the network does not distinguish. Call a partition $\mathcal P$ of the communities \emph{equitable} if $\sum_{l\in B'}M_{kl}=\sum_{l\in B'}M_{k'l}$ for all blocks $B,B'$ of $\mathcal P$ and all $k,k'\in B$, and let $E_{\mathcal P}$ be the vectors that are constant on each block. The orbits of any symmetry of $(C,w)$ form an equitable partition, and so does the single block when all mean degrees are equal.

\begin{lemma}[Equitable partitions remove the tilt]\label{lem:equitable}
If $\mathcal P$ is equitable, then $\psi\in E_{\mathcal P}$, and $\vartheta_i\equiv0$ for every simple eigenvalue $\lambda_i$ with $|\lambda_i|>1$ whose eigenvector is not in $E_{\mathcal P}$. In particular, if $K=2$ and $\psi_0=\psi_1$, then $d_0=d_1$ and $\vartheta_2\equiv0$.
\end{lemma}

\begin{proof}[Proof of \cref{lem:equitable}]
Equitability says $ME_{\mathcal P}\subseteq E_{\mathcal P}$. The restriction of $M$ to $E_{\mathcal P}$, in the basis of block indicators, is a nonnegative irreducible matrix, so it has a positive eigenvector; as a vector of $E_{\mathcal P}$ this is a positive eigenvector of $M$, hence a multiple of $\psi$ by the Perron--Frobenius theorem. Since $M$ is diagonalisable, the invariant subspace $E_{\mathcal P}$ is the sum of its intersections with the eigenspaces of $M$. If $\lambda_i$ is simple and $\varphi_i\notin E_{\mathcal P}$, the intersection with its eigenspace is $\{0\}$, so $E_{\mathcal P}$ lies in the span of the other eigenvectors and $\ell_i^\top x=0$ for every $x\in E_{\mathcal P}$.

Now $E_{\mathcal P}$ is a closed subspace that contains $\one$ and is closed under $M$, entrywise products and entrywise functions. In the proofs of \cref{prop:tilt,thm:spectral}, the front starts at $\rho^{-L}\tau\psi\in E_{\mathcal P}$, so every iterate $F_0^n(\rho^{-L}\tau\psi)$ and the limit $a_\tau(s)$ lie in $E_{\mathcal P}$. So do $\hat e_\tau(s)$, every term of $\mathcal V_\tau(s)$ and $\hat e_\tau(s)\circ\mathcal V_\tau(s)$, so every term of the series for $\hat Y_i(\tau)$ (Step~6) vanishes, and $\vartheta_i\equiv0$. For $K=2$, $\psi_0=\psi_1$ means $M\one=\rho\one$, that is $d_0=d_1$, and the single block is equitable while $\varphi\notin\operatorname{span}(\one)$.
\end{proof}

If $\mathcal P$ merges two communities, then either $\vartheta_2\equiv0$ or $\varphi\in E_{\mathcal P}$ takes equal values on them; either way the leading tilt term cannot separate them. So with two communities a tie removes the tilt altogether, and the tilt can decide between tied communities only when $K\ge3$ and no equitable partition merges them. Let $S=\{k:\psi_k=\max_l\psi_l\}$, and write $\psi_{\max}=\max_l\psi_l$.

\begin{theorem}[Tied targets]\label{thm:tied}
Suppose $|S|\ge2$ and $S$ is not the set of all communities, let $k_+\in S$, and fix $r_1,\delta,\eta>0$. Consider budgets with $\sigma_A,\sigma_B\ge r_1T$.
\begin{enumerate}[label=(\alph*)]
\item If $\Theta(x)(\varphi_{k_+}-\varphi_k)\ge\delta$ for every $x>0$ and every $k\in S\setminus\{k_+\}$, there is $T_0>0$ such that, for $T\le T_0$, every best response of either party to every strategy of its rival, pure or mixed, puts at least a share $1-\eta$ of its seeds in $k_+$.
\item In general, there is $T_0>0$ such that, for every $T\le T_0$ with $\Theta(\psi_{\max}T)(\varphi_{k_+}-\varphi_k)\ge\delta$ for all $k\in S\setminus\{k_+\}$, in every equilibrium, pure or mixed, every allocation that either party uses puts at least a share $1-\eta$ of its seeds in $k_+$.
\item If $\lambda_2<-1$ and $S=\{k,l\}$, then $\Theta(\rho x)=-\Theta(x)$. So if the condition of (b) holds at $T$ with $k_+=k$, it holds at $T/\rho$ with $k_+=l$, and along $T,T/\rho,T/\rho^2,\dots$ the equilibrium target alternates between the two tied communities.
\end{enumerate}
Equilibria in mixed strategies exist for every $T<\min_kw_k$ by Glicksberg's theorem \citep{Glicksberg_1952}, since payoffs are continuous.
\end{theorem}

\begin{proof}[Proof of \cref{thm:tied}]
Let $g_S=\psi_{\max}-\max_{k\notin S}\psi_k>0$ and $\psi_{\min}=\min_k\psi_k$. By \cref{lem:tiltpay}, $u_A=\xi(L+Q)+o(T^{1-\alpha})$ with $L=\psi^\top a/s$ and $Q=\Theta(s)s^{-1-\alpha}(\varphi^\top a\,\psi^\top b-\psi^\top a\,\varphi^\top b)$, and $|Q|\le CT^{1-\alpha}$ because $\Theta$ is bounded and $s\ge\psi_{\min}T$. All bounds below hold uniformly in the rival's allocation, so they hold after integrating over a mixed strategy of the rival; we argue for $A$, and $B$ is symmetric.

\emph{Step 1 (seeds outside $S$).} Let $a$ be a best response, $m=\sum_{k\notin S}a_k$, and let $a'$ move this mass into $S$. Then $\psi^\top a'-\psi^\top a\ge g_Sm$, and since $X\mapsto X/(X+Y)$ is concave with $Y=\psi^\top b\ge\psi_{\min}r_1T$, $L(a',b)-L(a,b)\ge\psi_{\min}r_1g_S\,m/(\psi_{\max}^2T)$. This is at most $2CT^{1-\alpha}+o(T^{1-\alpha})$, so $m/\sigma_A\le C'T^{1-\alpha}/(r_1^2g_S)$.

\emph{Step 2 (seeds within $S$).} Let $a$ be a best response, $m_-=\sum_{k\in S\setminus\{k_+\}}a_k$, and let $a'$ move this mass to $k_+$. Since $\psi$ is constant on $S$, $\psi^\top a'=\psi^\top a$, so $s$ and $L$ do not change, and
\[
Q(a',b)-Q(a,b)=\Theta(s)\,s^{-1-\alpha}\,\psi^\top b\sum_{k\in S\setminus\{k_+\}}a_k(\varphi_{k_+}-\varphi_k).
\]
In case (a), $\Theta(s)(\varphi_{k_+}-\varphi_k)\ge\delta$. In case (b), Step 1 applies to every allocation used by either party in an equilibrium, so $\psi_{\max}T(1-C''T^{1-\alpha})\le s\le\psi_{\max}T$. Because $\Theta$ is continuous and $\Theta(\rho x)=\pm\Theta(x)$, it is uniformly continuous in $\log x$, so for small $T$, $\Theta(s)(\varphi_{k_+}-\varphi_k)\ge\delta/2$. In both cases $Q(a',b)-Q(a,b)\ge\frac\delta2(\psi_{\max}T)^{-1-\alpha}\psi_{\min}r_1T\,m_-=c\,\delta\,T^{1-\alpha}\,m_-/T$. Since $a$ is a best response, $c\delta T^{1-\alpha}m_-/T\le o(T^{1-\alpha})$, so $m_-/\sigma_A\to0$. With Step 1, the share in $k_+$ exceeds $1-\eta$ for small $T$. Part (c) follows from $\vartheta_2(\rho x)=-\vartheta_2(x)$ (\cref{thm:spectral}). Existence: strategy sets are compact, and $u_A=a^\top v(a+b)$ is continuous because $v$ is continuous on $[0,1)^K\setminus\{0\}$ (\cref{thm:L}).
\end{proof}

Numerically, the transfer of \cref{lem:tiltpay} matches exact payoffs at profiles with $a\not\propto b$: the ratio of actual to predicted transfer is 0.97 at $T=10^{-7}$ in the tied network below and 0.997 in a generic two-community network (\texttt{tiltpay\_check.py}). Within $S$ the growth weights are equal, so $\Theta(s)\varphi_k$ ranks the tied communities by per-seed territory to next order: both parties seed the tied community whose seeds hold the most. We checked the theorem numerically on two networks with an accidental tie $\psi_0=\psi_1>\psi_2$ (\texttt{neartie\_*.py}). In the first, $\lambda_2=1.785$ and $\vartheta_2\approx-0.093$ is constant to about eight digits, so (a) holds with $k_+=0$. There the exact per-seed gap $(v_0-v_1)/\bar v$ is 0.97 times its prediction at $T=10^{-6}$, and against four rival allocations $A$'s best response puts all its seeds in community 0 at $T\le10^{-5}$, but only 52.5--55\% at $T=10^{-2}$. In the second, $\lambda_2=-2.59$. The alternating term of (c) has the predicted size and sign, but $\vartheta_2\approx4\times10^{-3}$ is small, and a non-alternating term of order $T^{2(1-\alpha)}$ dominates down to $T\approx10^{-13}$, where double precision runs out. So the alternation of (c) is real but not visible at any computable budget. With two communities a tie removes the tilt (\cref{lem:equitable}), so smaller terms, which our expansions do not identify, set the target. Numerically, near such a tie the tilt shrinks in proportion to the gap $g$ and does not reverse the lottery's target; the next-order terms instead move best responses to interior splits at moderate $T$. With three or more communities, small positive gaps are covered by \cref{thm:neartie} below.

\begin{proposition}[Uniformity in the network]\label{prop:unif}
Let $\mathcal M$ be a compact set of networks $(w,C,p)$ with $w>0$, whose offspring matrices are primitive with $\rho>1$ and have $\lambda_2$ simple with $|\lambda_2|>\max(1,|\lambda_i|)$ for $i\ge3$, and normalise $\varphi$ continuously on $\mathcal M$ (possible on a small enough neighbourhood of any such network). Then $\vartheta_2(\tau)$ is jointly continuous in $\tau$ and the network. The expansion $v=y[\psi+c\varphi+r]$, with $c=s^{1-\alpha}(\Theta(s)+o(1))$ and $\|r\|=o(s^{1-\alpha})$, holds uniformly over $\mathcal M$; $\sup_{\mathcal M}\sup_N|R(N)-\xi|\le C\varepsilon$; and the error in \cref{lem:tiltpay} is uniform over $\mathcal M$.
\end{proposition}

\begin{proof}[Proof of \cref{prop:unif}]
The constants in Steps 1--5 of the proof of \cref{prop:tilt} depend on the network only through the following quantities: $\|M\|$; $\psi$, $\bar b$, $\rho$ and $\lambda_2$ with their left and right eigenvectors, and the spectral projector onto the remaining eigenvectors (all continuous, since $\rho$ and $\lambda_2$ are simple and isolated); $\sup_m\|M^m\|/\rho^m$ and the corresponding bounds for the projected powers, whose constants are at most the condition number of $W^{1/2}$ because $W^{1/2}MW^{-1/2}$ is symmetric; $\zeta$; and $\rho(\diag(\one-\zeta)M)<1$. All are continuous on $\mathcal M$; $\zeta$ is continuous by the implicit function theorem, since $I-\diag(\one-\zeta)M$ is invertible. So the constants can be chosen uniformly.
\begin{itemize}
\item In Step 2, $\max(|\lambda_2|,1)/\rho\le1-c$.
\item In Step 3, the Cauchy increments are at most $C\tau^2\rho^{s-L}$, so $a_\tau(s)$ is a uniform limit of functions continuous in $(\tau,\text{network})$, and is itself continuous.
\item In Step 5, by compactness finitely many weighted max-norms serve all of $\mathcal M$, with a common $\delta$ and a common $r<1$. The functions $a_1(s)$ are nondecreasing in $s$ and continuous, and converge to the continuous limit $\zeta$, so by Dini's theorem the convergence is uniform and one $S_0$ serves all of $\mathcal M$.
\end{itemize}
Step 4's bound is explicit. In Step 6, for $i=1,2$, the terms of $\lambda_i^{-t}y_i$ therefore converge to those of $\hat Y_i(\tau)$ uniformly over $N$ and $\mathcal M$, and they are dominated by $C|\lambda_i|^s$ with $|\lambda_i|\ge1+c$. Hence $\lambda_i^{-t}y_i-\hat Y_i(\tau)\to0$ uniformly, and $\hat Y_i$ is jointly continuous by dominated convergence. The identity $\hat Y_1(\tau)=\xi\bar b/\tau$ of Step~7 identifies a limit network by network, so it needs no uniformity. For the component of $v$ along the remaining eigenvectors, the bounds of \cref{thm:spectral}, applied through the projected powers, give a relative size $O((\lambda_3^*/\rho)^t+\rho^{-t}(1+t))$ with uniform constants, where $\lambda_3^*=\max_{i\ge3}|\lambda_i|$. This is $o((|\lambda_2|/\rho)^t)$ uniformly, since $\lambda_3^*\le(1-c)|\lambda_2|$ and $|\lambda_2|\ge1+c$ on $\mathcal M$. This gives the expansion and the continuity of $\vartheta_2$.

For $R$, let $u>0$ be the Perron vector of $J=\diag(\one-\zeta)M$. By continuity there are $\delta>0$, $r<1$ and $\varepsilon_0>0$, uniform on $\mathcal M$, with the following property. For $q\le\varepsilon_0\one$, $F_q$ maps $U=\{x:\zeta-\delta u\le x\le\one\}$ into itself, because $F_q(x)\ge F_0(\zeta-\delta u)=\zeta-\delta\rho(J)u+O(\delta^2)\ge\zeta-\delta u$. Moreover $|F_q(x)-F_q(x')|\le K_\delta|x-x'|$ entrywise on $U$, with $K_\delta=\diag(e^{-M(\zeta-\delta u)})M$ and $\rho(K_\delta)\le r$. So $F_q$ is an $r$-contraction on $U$ in the max-norm weighted by the Perron vector of $K_\delta$. By Steps 4--5 and Dini's theorem, $A(t+S_0)\in U$ for small $\varepsilon$, uniformly. Since $A$ is nondecreasing and converges to the least fixed point $\pi(q)$, the point $\pi(q)$ is the unique fixed point of $F_q$ in $U$. It therefore lies within $\|F_q(\zeta)-\zeta\|/(1-r)\le C\varepsilon$ of $\zeta$, because $F_q(\zeta)-\zeta=q\circ e^{-M\zeta}$. With $R=w^\top\pi(q)$ (\cref{prop:total}), this gives $|R-\xi|\le C\varepsilon$. The proof of \cref{lem:tiltpay} then applies verbatim, with uniform errors.
\end{proof}

Near a tie, the lottery's preference and the tilt's can disagree. Then the budget decides between them.

\begin{theorem}[Near ties: a crossover]\label{thm:neartie}
Let $M_0$ satisfy the hypotheses of \cref{lem:tiltpay} with $S=\{k_+,k_-\}$ and $K\ge3$, and suppose $\Theta(x)(\varphi_{k_+}-\varphi_{k_-})>0$ for every $x$ at $M_0$ (this forces $\lambda_2>1$, since an anti-periodic $\Theta$ changes sign). Fix $r_1,\eta>0$. There are a neighbourhood $\mathcal M$ of $M_0$ and constants $T_0>0$ and $0<c_0<C_0$ with the following property. For every network in $\mathcal M$ and every $T\le T_0$ with $\sigma_A,\sigma_B\ge r_1T$, let $\gamma=\psi_{k_-}-\psi_{k_+}$ (a signed gap).
\begin{enumerate}[label=(\roman*)]
\item If $\gamma\le c_0T^{1-\alpha}$, every best response of either party, to every strategy of its rival, puts at least a share $1-\eta$ of its seeds in $k_+$, the community the tilt favours.
\item If $\gamma\ge C_0T^{1-\alpha}$, every best response puts at least a share $1-\eta$ in $k_-$, the community the lottery favours.
\end{enumerate}
So for a network in $\mathcal M$ with a small gap $\gamma>0$, the target is $k_+$ when $(\gamma/c_0)^{1/(1-\alpha)}\le T\le T_0$ and $k_-$ when $T\le(\gamma/C_0)^{1/(1-\alpha)}$. As the budget shrinks, the target switches from the tilt's choice to the lottery's at a budget of order $\gamma^{1/(1-\alpha)}$.
\end{theorem}

\begin{proof}[Proof of \cref{thm:neartie}]
Choose $\mathcal M$ compact and small. By \cref{prop:unif} and continuity, the following hold on $\mathcal M$:
\begin{itemize}
\item \cref{lem:tiltpay} holds with uniform error;
\item $\Theta(x)(\varphi_{k_+}-\varphi_{k_-})\ge\delta>0$ for all $x$, since $\Theta$ is jointly continuous and (anti-)periodic in $\log x$;
\item $|\Theta|\le C$ and $\Theta$ has a common modulus of continuity $\omega$ in $\log x$;
\item $\psi_{\min},\psi_{\max}$ and $\alpha$ lie in compact subsets of $(0,\infty)$ and $(0,1)$, the gap from $S$ to the other communities is at least $g_0>0$, and $|\gamma|\le\bar\gamma$, where $\bar\gamma$ can be made as small as we like.
\end{itemize}
Step 1 of the proof of \cref{thm:tied} applies with $S=\{k_+,k_-\}$, moving the mass to whichever of the two has the larger $\psi$ and with $g_0-\bar\gamma$ in place of $g_S$, so each party's share outside $S$ is at most $CT^{1-\alpha}$. Write $L$ and $Q$ as there, and let $a$ be a best response.

(i) Let $m_-=a_{k_-}$ and let $a'$ move this mass to $k_+$. Then $\psi^\top a'-\psi^\top a=-\gamma m_-$, and since $\partial L/\partial X\le1/s\le1/(\psi_{\min}T)$, $L(a',b)-L(a,b)\ge-\gamma^+m_-/(\psi_{\min}T)$. Write $B=\varphi^\top a\,\psi^\top b-\psi^\top a\,\varphi^\top b$, so that $B(a')-B(a)=m_-[(\varphi_{k_+}-\varphi_{k_-})\psi^\top b+\gamma\varphi^\top b]$, and $s'=s-\gamma m_-$. Then
\[
Q(a',b)-Q(a,b)=\Theta(s)s^{-1-\alpha}\bigl(B(a')-B(a)\bigr)+\bigl[\Theta(s')s'^{-1-\alpha}-\Theta(s)s^{-1-\alpha}\bigr]B(a').
\]
The first term is at least $(c_1\delta-C\bar\gamma)T^{1-\alpha}m_-/T$ with $c_1=\psi_{\min}r_1\psi_{\max}^{-1-\alpha}$. In the second, $|B(a')|\le CT^2$ and $|\log(s'/s)|\le C\bar\gamma/r_1$, so it is at least $-CT^{1-\alpha}[\omega(C\bar\gamma/r_1)+\bar\gamma]$. Here $c_1$ and the constants $C$ are taken as their worst values over $\mathcal M$. Take $c_0=c_1\delta\psi_{\min}/4$ and $\bar\gamma$ with $C\bar\gamma\le c_1\delta/4$; since (i) only weakens as $c_0$ decreases, we may also take $c_0<C_0$. Then
\[
u_A(a',b)-u_A(a,b)\ge\xi\frac{c_1\delta}4T^{1-\alpha}\frac{m_-}T-CT^{1-\alpha}\bigl[\omega(C\bar\gamma/r_1)+\bar\gamma\bigr]-o(T^{1-\alpha}).
\]
Since $a$ is a best response, $m_-/T\le C'[\omega(C\bar\gamma/r_1)+\bar\gamma]/\delta+o(1)$. Shrinking $\mathcal M$ and $T_0$ makes this at most $r_1\eta/2$, which with Step 1 gives (i).

(ii) Let $m_+=a_{k_+}$ and let $a'$ move this mass to $k_-$. Now $\psi^\top a'-\psi^\top a=\gamma m_+\ge0$, and by concavity $L(a',b)-L(a,b)\ge c_2\gamma m_+/T$ with $c_2=\psi_{\min}r_1/\psi_{\max}^2$. The same bounds give $Q(a',b)-Q(a,b)\ge-C_QT^{1-\alpha}m_+/T-CT^{1-\alpha}[\omega(C\bar\gamma/r_1)+\bar\gamma]$. With $C_0=2C_Q/c_2$ and $\gamma\ge C_0T^{1-\alpha}$, the gain is at least $\xi C_QT^{1-\alpha}m_+/T$ minus the same small terms, and the conclusion follows as in (i).
\end{proof}

The theorem also covers exact ties, $\gamma=0$, under the uniform-sign condition of \cref{thm:tied}(a). We checked the crossover in the first tied network above, raising $c_{11}$ by $0.002$ to $0.05$, so that $\gamma$ runs from $3.8\times10^{-4}$ to $9.4\times10^{-3}$ (\texttt{neartie\_crossover.py}). With the rival at $(\frac12,\frac12,0)$ and equal budgets, $A$'s preference between seeding only $k_+=0$ and only $k_-=1$ changes sign once on a grid of half-decade steps in $T\in[10^{-11},10^{-2}]$, at budgets $T^*$ from $1.5\times10^{-7}$ to $1.3\times10^{-3}$. The local slope of $\log T^*$ against $\log\gamma$ at the two smallest gaps is 2.74, against $1/(1-\alpha)=2.72$; over all five gaps the fitted slope is 2.81.

Numerically, the rescaled first and second derivatives approach their limits at rate roughly $\varepsilon$, also at boundary profiles and across them via slightly negative densities (\cref{lem:negdens}); for the parameters of \cref{tab:viralacc} they are within 0.3\% at $\varepsilon=10^{-4}$ when $\lambda_2<1$, and within 11\% when $\lambda_2>1$, as \cref{prop:tilt} predicts. At moderate budgets, convexity of territories remains a numerical finding.

\section{Moderate budgets: favourites, underdogs and the common pot}\label{sec:moderate}

\Cref{cor:smallexact,cor:dominant} describe the exact game for small budgets. This section studies it at moderate budgets, where it is no longer close to the lottery, combining exact identities with computation.

\subsection{Equal budgets: favourites escalate, underdogs retreat}

In the parameter sweep of \citet{KR_companion_A}, strategic substitutes fail in 22 of 52 viral cases. This subsection studies the exact game with equal budgets numerically. The leading-order lottery is used only as a heuristic guide to the numbers. At leading order every party has a strictly dominant strategy, all seeds in $k^*$ (\cref{cor:viralseed}). So the curvature of the lottery describes the game away from its equilibrium, and the exact game at moderate budgets is not close to the lottery in any proved sense. With two communities and equal budgets $\sigma$, territories depend on $(x,y)$ only through $z=x+y$. Writing $\Lambda=v_0-v_1$, with derivatives in $z$,
\begin{equation}\label{eq:crossviral}
\frac{\partial^2u_A}{\partial x^2}=\sigma\,[2\Lambda'+m],\qquad\frac{\partial^2u_A}{\partial x\,\partial y}=\sigma\,[\Lambda'+m],\qquad m=x\,v_0''+(1-x)\,v_1'' .
\end{equation}
Below the threshold, near ties, $m=0$ and $\Lambda'<0$ to leading order \citep{KR_companion_A}, so choices are substitutes. Above it, if payoffs are concave, complements require $m>-\Lambda'>0$: territories must be \emph{convex} in the allocation, weighted by one's own seeds. A contest produces exactly this convexity, since $v\propto1/(\psi^\top N)$.

\begin{proposition}[The lottery game]\label{prop:lotterycross}
In the lottery game $u_A=\xi X/(X+Y)$, with $X=\psi^\top a$ and $Y=\psi^\top b$, for reallocations $z_A,z_B\in\Zs$,
\begin{gather*}
\frac{\partial^2u_A(a+tz_A,b)}{\partial t^2}=-\frac{2\xi(\psi^\top z_A)^2\,Y}{(X+Y)^3}\le0,\\
\frac{\partial^2u_A(a+tz_A,b+sz_B)}{\partial t\,\partial s}=\frac{\xi(\psi^\top z_A)(\psi^\top z_B)(X-Y)}{(X+Y)^3}.
\end{gather*}
Payoffs are concave, and along a common direction choices are strategic complements for the favourite ($X>Y$) and substitutes for the underdog ($X<Y$).
\end{proposition}

\begin{proof}[Proof of \eqref{eq:crossviral} and \cref{prop:lotterycross}]
With equal budgets, $u_A=\sigma[xv_0(z)+(1-x)v_1(z)]$ and $z=x+y$; differentiating twice gives \eqref{eq:crossviral}. For the lottery game, $f(X,Y)=X/(X+Y)$ has $f_{XX}=-2Y/(X+Y)^3$ and $f_{XY}=(X-Y)/(X+Y)^3$, and $X,Y$ are linear in $a,b$ with $\partial X/\partial t=\psi^\top z_A$ and $\partial Y/\partial s=\psi^\top z_B$.
\end{proof}

This is the favourite/underdog result of \citet{Dixit_1987}, who shows for logit contests that the cross-partial of the winning probability is positive exactly when the player is the favourite, applied with seeds weighted by their growth; the proposition adds nothing to it beyond the weights. Its content for our game comes from \cref{cor:smallexact}. For small budgets the \emph{exact} game's own and cross curvatures, rescaled, converge uniformly to these lottery curvatures, including at profiles that leave a community unseeded. So for small budgets the favourite sees complements and the underdog substitutes in the exact game, at every profile. But by \cref{cor:dominant} seeding $k^*$ is then strictly dominant, with equal or unequal budgets, so these curvatures change no best response: at small budgets the proposition describes the shape of payoffs, not behaviour. When the rival pushes into the fastest-growing community, a party that is ahead in the race for the giant has a reason to follow, and a party that is behind has a reason to retreat toward communities whose periphery pays. Whether the exact game keeps this pattern at moderate budgets is a numerical question, studied next.

\paragraph{The exact game.} We computed the exact two-community game with equal budgets on a grid of viral cases: $w_0\in\{0.2,0.34,0.5\}$, $c_{00}/c_{11}\in\{1,1.7,3,5\}$, $\rho\in\{1.2,1.5,2,3\}$ and $\sigma\in\{0.005,0.01,0.02,0.05,0.1,0.15\}$, excluding the exactly symmetric network and the 32 cases that violate \ref{S2}: 232 cases.
\begin{enumerate}[label=(\roman*)]
\item A party's payoff is concave in its own allocation at every profile, in every case.
\item In all 107 cases with an interior symmetric equilibrium, choices are local strategic substitutes at the equilibrium. This follows from an exact identity (\cref{lem:symR}): at a symmetric profile the cross-partial equals half the curvature of total reach along the reallocation, and total reach is concave under the condition of \cref{thm:Rconcave}, which every case of the grid satisfies.
\item Complements occur away from equilibrium, and when $|\lambda_2|<1$ almost only for the favourite. Of 696 points on interior best-response curves with a positive slope (on a grid of $\sigma\in\{0.005,0.02,0.05,0.15\}$), 678 (97\%) have the responding party ahead in the $\psi$-weighted contest. Being the favourite is not sufficient: 40\% of favourite points still show substitutes, because the periphery and collision terms pull the other way. When $\lambda_2>1$ the rule breaks down, and underdogs show complements too (356 of the 1{,}172 points with a positive slope), because each community runs its own race.
\item Complements become more common with larger budgets and faster spread. The share of cases with some complement region rises from 6 of 44 at $\sigma=0.005$ to 28 of 28 at $\sigma=0.1$ and $0.15$, and from 24 to 36 of 58 as $\rho$ rises from 1.2 to 3.
\end{enumerate}
The sweep's ``failures'' compared best responses to a rival who puts \emph{everything} in one community. Those profiles are very unequal, so one party is clearly the favourite. They reflect the favourite's escalation, not a breakdown of substitutes at equilibrium. Item (ii) is proved by \cref{lem:symR,thm:Rconcave}; items (i), (iii) and (iv) are numerical.

\subsection{Unequal budgets: the large party is the favourite}\label{sec:viralunequal}

With unequal budgets, \cref{cor:viralseed} still sends both parties to $k^*$ when budgets are small: the contest gradient is of order $1/T$ and swamps every other term. Differentiation is therefore a moderate-budget effect. An exact identity separates its two sources.

\begin{lemma}[Share of the pot plus a transfer]\label{lem:Vsplit}
For any budgets and any $K$, with $X=\psi^\top a$, $Y=\psi^\top b$, $s_A=X/(X+Y)$ and $r=Qv(N)$,
\[
u_A(a,b)=s_A\,R(N)+\frac{(Y a-X b)^\top r(N)}{X+Y}.
\]
The second term is zero-sum between the parties and does not depend on the Perron component of $v$.
\end{lemma}

\begin{proof}[Proof of \cref{lem:Vsplit}]
Write $v=c\,\psi+r$ with $c=\ell^\top v$ and $r=Qv$. By \cref{lem:decomp} and \cref{prop:total}, $u_A=a^\top v=cX+a^\top r$ and $R=N^\top v=c(X+Y)+N^\top r$. Eliminating $c$,
\[
u_A=\frac{X}{X+Y}\bigl(R-N^\top r\bigr)+a^\top r=s_AR+\frac{\bigl((X+Y)a-X(a+b)\bigr)^\top r}{X+Y}=s_AR+\frac{(Ya-Xb)^\top r}{X+Y}.
\]
Exchanging the roles of $A$ and $B$ changes the sign of $Ya-Xb$, so the transfers sum to zero; and $\psi^\top(Ya-Xb)=YX-XY=0$, so adding a multiple of $\psi$ to $r$ does not change the transfer. (Numerically the identity holds to $2\times10^{-16}$ on random three-community networks.)
\end{proof}

Party $A$ thus receives its growth-weighted share of total reach, plus a zero-sum transfer produced by crowding and early collisions. Keeping only the first term gives the \emph{common-pot contest} $u_A=s_AR(a+b)$, $u_B=s_BR(a+b)$, which can be solved for any $K$. The common-pot contest is a heuristic for the exact game, not an approximation with a proved error bound. The transfer vanishes whenever the parties use the same shares ($a\propto b$ gives $Ya=Xb$), so it is small in \emph{levels} near such profiles: at the exact equilibria computed below it is a median 0\% of the party's payoff (90th percentile 0--10\%, rising with the budget). Its \emph{gradient} does not vanish, however. As a share of the marginal value to $A$ of moving seeds between communities at equilibrium, the transfer accounts for a median 11\% at $T=0.01$, 45\% at $T=0.04$, 76\% at $T=0.1$ and nearly all of it at $T=0.2$. So the common pot approximates payoffs well but incentives poorly, and no useful bound on the distance between the two games' equilibria holds at moderate budgets: the exact game differentiates the parties' allocations in 108 cases in which the common-pot contest does not. For small budgets the two games do agree to second order (\cref{cor:smallexact}). (Code: \texttt{transfer\_size.py}.)

\begin{proposition}[Common-pot contest]\label{prop:Vunequal}
Let $\sigma_A\ge\sigma_B>0$ and let $R$ be differentiable at a profile $(a,b)$ at which both parties satisfy the first-order conditions of the common-pot contest on $\simplex(\sigma_A)$ and $\simplex(\sigma_B)$; every equilibrium is such a profile. Then:
\begin{enumerate}[label=(\roman*)]
\item the larger party is the favourite: $X\ge Y$;
\item the smaller party seeds faster-growing communities: $Y/\sigma_B\ge X/\sigma_A$, and if $X>Y$ then $\psi_k\le\psi_j$ for every $k$ seeded by $A$ and every $j$ seeded by $B$;
\item party $A$ ranks communities by $t_A\psi_k+\partial_kR(N)$ and party $B$ by $t_B\psi_k+\partial_kR(N)$, where $t_A=(Y/X)\,R/(X+Y)$ and $t_B=(X/Y)\,R/(X+Y)$.
\end{enumerate}
\end{proposition}

\begin{proof}[Proof of \cref{prop:Vunequal}]
Since $X,Y>0$,
\[
\frac{\partial u_A}{\partial a_k}=\psi_k\frac{Y R}{(X+Y)^2}+s_A\,\partial_kR=s_A\bigl(t_A\psi_k+\partial_kR\bigr),
\]
and similarly for $B$ with $t_B$; $\partial_kR$ is the same for both parties because $R$ depends on $a+b$ only. This proves (iii). The first-order conditions on the simplex say that every seeded community maximises the marginal payoff, so $A$ seeds only in $S(t_A)$ and $B$ only in $S(t_B)$, where $S(t)=\arg\max_k(t\psi_k+\partial_kR)$. If $t<t'$, $k\in S(t)$ and $j\in S(t')$, adding $t\psi_k+\partial_kR\ge t\psi_j+\partial_jR$ and $t'\psi_j+\partial_jR\ge t'\psi_k+\partial_kR$ gives $(\psi_k-\psi_j)(t-t')\ge0$, so $\psi_k\le\psi_j$. Note that $t_B/t_A=(X/Y)^2$.

(i) Suppose $X<Y$. Then $t_A>t_B$, so every community seeded by $A$ has $\psi$ at least as large as every community seeded by $B$. Since $X/\sigma_A$ and $Y/\sigma_B$ are averages of $\psi$ over the seeded communities, $X/\sigma_A\ge Y/\sigma_B$, so $X\ge(\sigma_A/\sigma_B)Y\ge Y$, a contradiction.

(ii) If $X>Y$, then $t_B>t_A$, the ordering of supports follows, and averaging gives $X/\sigma_A\le Y/\sigma_B$. If $X=Y$, then $Y/\sigma_B=X/\sigma_B\ge X/\sigma_A$.
\end{proof}

The logic is Cournot's again. A party that holds a share $s$ of the giant gains $s$ of every extra person reached, and gains less from taking share the more it already holds. The large party therefore puts more weight on the marginal total reach $\partial_kR$---the planner's criterion, equal to $\varpi_k$ for few seeds (\cref{prop:Vtotal})---and moves toward the planner's community first. The small party mostly takes share and stays in $k^*$. This is the viral counterpart of the small-party concentration result of \citet{KR_companion_A}, with growth weights $\psi$ in place of territories. Together with \cref{prop:lotterycross}, (i) suggests that at equilibrium the large party is the favourite, whose choices are complements, and the small party the underdog, whose choices are substitutes. The numerics below test this suggestion in the exact game.

\paragraph{The exact game.} We computed the exact two-community game on the grid of the previous subsection with total budget $T\in\{0.01,0.04,0.1,0.2\}$ and the small party's share of it $\sigma_B/T\in\{0.2,0.35,0.5\}$, excluding the 48 cases with $T=w_0=0.2$, which violate \ref{S2}: 480 cases, 320 of them with unequal budgets (\cref{app:viralnum}).
\begin{enumerate}[label=(\roman*)]
\item Payoffs are concave in own allocation in every case. The composed best-response map crossed the diagonal exactly once in each case, on grids of 401 and of 1{,}601 rival strategies, so we found one equilibrium in each; this does not exclude equilibria between grid points. With equal budgets it is symmetric.
\item In all 320 unequal cases the large party is the favourite ($X>Y$) and puts a weakly smaller share of its seeds in $k^*$ than the small party. The share is strictly smaller in 155 cases; in 161 both parties put everything in $k^*$, and in 4, all with $\lambda_2>1$, both choose the same interior split.
\item Differentiation grows with the budget: the parties' allocations differ in 11\%, 34\%, 67\% and 100\% of unequal cases at $T=0.01$, $0.04$, $0.1$ and $0.2$. It also occurs when the $\psi$- and $\varpi$-rankings agree (21 of 60 cases), so it is not only the pull of the periphery. The transfer term of \cref{lem:Vsplit} reinforces it: the common-pot contest differentiates in 47 cases, every one of which differentiates in the exact game, and the exact game differentiates in 108 more.
\item In the 161 cases where both parties put everything in $k^*$, the cross-partials have no behavioural meaning, since neither best response moves. In the other 159 the large party's equilibrium allocation is interior, and its choices are complements in 148; with own concavity, this is the sign of its best-response slope. The small party's allocation is interior in 101 of these, and its choices are substitutes in all 101. The 11 exceptions all have the less unequal split $\sigma_B/T=0.35$ and mostly the slowest spread ($\rho=1.2$), where the contest's cross term, proportional to $X-Y$, is weak and crowding dominates. Unlike the off-equilibrium pattern with equal budgets, this holds when $\lambda_2>1$ as well. Levels and responses should not be confused: the small party is the \emph{more} concentrated in $k^*$, but it is the one that backs off when its rival pushes further in.
\item Both parties over-target $k^*$ relative to the planner in every case, and the large party is never farther from the planner's allocation than the small party (strictly closer in 155 cases). Unequal budgets therefore reduce rent-seeking: holding $T$ fixed, moving from an equal split to 80/20 raises total reach in 55 of 160 configurations, by up to 7.8 percentage points of efficiency (reach as a share of the planner's optimum), and never lowers it by more than $4\times10^{-5}$, which is numerical error. Mean efficiency is 0.962, 0.964 and 0.969 at the 50/50, 65/35 and 80/20 splits, and the minimum rises from 0.778 to 0.853.
\end{enumerate}
For small budgets, item (i) and the over-targeting in item (v) are theorems about the exact game (\cref{cor:smallexact,cor:dominant,cor:rent}): both parties put everything in $k^*$, which they over-target when the planner's target differs, and the equilibrium is unique. At the moderate budgets of the grid all five items are numerical findings, which \cref{prop:Vunequal} explains heuristically. The common-pot contest is not close to the exact game there, as the 108 exact-only differentiating cases show. Proving the items at moderate budgets, and extending them to $K\ge3$, is open.

\section{Village networks above the threshold}\label{sec:villages}

We use the 69 Karnataka village networks of \citet{Banerjee_2013}, split into two caste blocs (SC/ST against OBC/General) and fitted by a two-community SBM as in \citet{KR_companion_A}, with the transmission probability $p$ varied over a grid.

\paragraph{Villages are viral at moderate $p$, and so is each bloc.} The fitted two-bloc SBM reaches the epidemic threshold at $p_c=1/\rho(CW)$, with median 0.128 (interquartile range 0.117--0.137). So $p=0.15$ is viral in 62 of 69 villages and $p=0.2$ in all of them. The second eigenvalue passes 1 at a median $p$ of 0.195, and $\lambda_2>1$ in 37 of 69 villages at $p=0.2$ and 63 at $p=0.3$. With two blocs this forces both blocs to be viral on their own ($M_{kk}>1$), which holds more widely: in 51 villages at $p=0.2$ and 67 at $p=0.3$. So the two caste blocs are cohesive enough to sustain a cascade on their own. With finer caste groups the two notions part. With three groups $\lambda_2>1$ in 26 and 40 of 45 villages at $p=0.2$ and $0.3$, but every group is viral on its own in only 8 and 18; with four groups the counts are 17 and 20 of 24 against 4 and 9. When $\lambda_2>1$ the next-order expansion of \cref{prop:Vnext} does not apply, so we use the exact formula throughout.

\paragraph{Viral spread breaks the near-tie.} The growth weights $\psi$ do not depend on $p$. In every two-bloc village the top bloc by $\psi$ is the one with the higher mean degree, and it coincides with the top bloc by multiplier just below the threshold (69 of 69): the parties' target is continuous across the threshold. But the gap is much wider. Across villages the median ratio of the two growth weights is 1.41 (interquartile range 1.18--1.97), against a median gap of 13.9\% between the two blocs' multipliers at $p=0.08$. A planner, by contrast, would target the other bloc: the top blocs by $\psi$ and by the periphery $\varpi$ differ in 68 of 69 villages at $p=0.2$ and in all at $p=0.3$. These are the conditions of \cref{cor:rent}.

\paragraph{The exact game at village seed densities.} \citet{KR_companion_A} computes the exact two-bloc equilibrium for every viral village at $p\in\{0.15,0.2,0.3\}$ with 10 or 30 seeds per party, and with 30 against 10 (600 cases, in which 9--28\% of surveyed adults are seeds). Both parties seed the top bloc $k^*$ above its population share in at least 98.5\% of cases, but both put all their seeds there in only 1--19\%. With 30 seeds against 10, the larger party puts a smaller share of its seeds in $k^*$ than the smaller party in 189 of 200 cases (180 by more than the solver's grid step of 0.0025) and the same share in the rest, as the common-pot contest of \cref{prop:Vunequal} predicts. In 97 of the 600 cases (6 with 10 seeds each, 29 with 30 against 10 and 62 with 30 each) total seeding exceeds the smaller bloc, so \ref{S2} fails and some strategy profiles would put more seeds in a bloc than it has adults. No computed equilibrium does so. At those infeasible profiles the solver evaluated the series of \cref{def:v} formally, with $1-q_k<0$, which has no meaning; the values there do not matter, because each computed equilibrium strategy maximises over a set that contains the party's feasible strategies, on which the payoffs are correct, and it is itself feasible. Each computed equilibrium therefore remains an equilibrium of the game restricted to feasible profiles. Uniqueness in the restricted game is not checked.

\paragraph{Separate caste contests.} \Cref{sec:tilt} suggests a second benchmark: the same village with its cross-bloc links removed, in which the parties play one Tullock contest per caste bloc (\cref{lem:sep}). We solved this block-separable game exactly for all 600 cases, using each bloc's own reach as the prize. The exact equilibrium share in $k^*$ is within a median 0.025--0.065 of the separable game's share, against 0.10--0.45 from the global lottery's prediction of 1. The separable game is the closer of the two in 79--96\% of cases in every group except the 18 cases at $p=0.3$ with $\lambda_2<1$, where the split is even. Cross-bloc links usually add a tilt toward $k^*$: the exact share is higher than the separable one in 553 of 600 cases (median difference 0.03), as \cref{prop:tilt} suggests, and lower by up to 0.11 in the other 47. When $\lambda_2>1$, so that both blocs are viral on their own, even the constant-prize rule of \cref{prop:blotto}, seeding in proportion to each bloc's own giant component, is within a median 0.03--0.06. At realistic seed densities the parties therefore contest each caste bloc separately rather than a single village-wide giant.

\paragraph{Limitations.} All village computations use the large-network limit of the fitted two-bloc SBM. The villages have a few hundred adults, and their graphs are clustered and far from tree-like, so the limit is a model of the village rather than a description of its graph. \citet{KR_companion_A} checks that the fitted model predicts best responses simulated on 23 of the real graphs, including viral transmission probabilities up to $p=0.2$. Below we also simulate the equilibria of this section on all 69 graphs. At these seed densities (9--28\% of adults) the asymptotic expansions of \cref{sec:viral} are also inaccurate (\cref{tab:viralacc}), which is why we compute with the exact formula: the lottery and the tilt serve only to interpret the results.

\paragraph{Simulation on the real graphs.} For each of the 600 cases we simulated the competing cascades on the village graph itself (adults with caste data, links of the survey network), under the model's rules: live-edge percolation with probability $p$, the per-informer tie rule, and seeds drawn uniformly within each bloc. Per-seed territories depend on the profile only through the number of seeds in $k^*$, so we estimated them for every such number from 1{,}000 runs, with common random numbers across profiles, and solved the game with the same spline and best-response method as the formula (\cref{app:viralnum}). We did the same on each graph with its cross-bloc links removed. The results support the formula-based findings, with two qualifications.
\begin{itemize}
\item The formula predicts the simulated equilibria: the median absolute difference in the share of seeds in $k^*$ is 0.012--0.037 across the six groups of \citet{KR_companion_A} ($p$ by $\lambda_2\gtrless1$), and the correlation across cases is 0.79.
\item The real-graph equilibrium is closer to that of the real graph without cross-bloc links than to the global lottery's prediction of 1 in 67--98\% of cases by group (79\%, 97\% and 100\% with 10 against 10, 30 against 10 and 30 against 30 seeds). Cross-bloc links raise the share in $k^*$ in 503 of 600 cases (median 0.02).
\item Both parties seed $k^*$ above its population share in 82\% of simulated cases, against 98.5\% for the formula; 65 of the 108 exceptions are within 0.02 of the population share.
\item With 30 seeds against 10, the larger party's share in $k^*$ is at most the smaller party's in 169 of 200 simulated cases; in the other 31 it exceeds it by at most 0.08 (median 0.015).
\end{itemize}
Best responses are flat near equilibrium, and in most cases the two best-response curves cross more than once within the solver's grid, so the simulated equilibrium shares are accurate only to about one or two grid steps. (Code: \texttt{fastsim.py}, \texttt{village\_sim\_check.py}.)

\section{Conclusion}\label{sec:conclusion}
Above the epidemic threshold, competition between seeded cascades is a lottery for the giant component, and this paper describes what lies beyond the lottery. To next order the giant is shared in proportion to growth weights plus a periphery term; each eigenvalue outside the unit disc adds a correction of predictable order, log-periodic for a positive eigenvalue and log-anti-periodic for a negative one. With two communities, and with more under order conditions, the tilt provably favours slower-growing communities; without those conditions this is a conjecture supported by computation. With no cross links, the contest splits into separate contests for each community. For small budgets the exact game inherits the lottery's first and second derivatives at every allocation: seeding the fastest-growing community is strictly dominant, and with two communities the payoffs have the favourite/underdog curvature, which becomes behaviourally relevant only when budgets grow. When growth weights tie, the tilt picks the target among the tied communities; this needs three or more communities, since a tie between two communities removes the tilt, and the tilt cannot separate communities merged by an equitable partition. Near a tie, the target switches from the tilt's choice to the lottery's as the budget falls below a level of order $\gamma^{1/(1-\alpha)}$, where $\gamma$ is the gap. At moderate budgets we find numerically that the larger party is the favourite, with strategic complements at equilibrium, and the smaller party the underdog; an exact share-plus-transfer decomposition explains the direction of this pattern but not its size. Three problems remain open: convexity of territories at moderate budgets, which we reduce to a pair-count inequality; the direction of the tilt with three or more communities without order conditions; and a crossover result connecting the tilted lottery to separate contests as cross links weaken.

\appendix
\section{Numerical method for the viral games}\label{app:viralnum}

For two communities, territories depend on the profile only through the seeds in community 0, $n_0=\sigma_Ax+\sigma_By$, where $x$ and $y$ are the parties' shares in community 0. We evaluate the exact territories (\cref{thm:L}) at 401 values of $n_0\in[0,T]$ and interpolate with cubic splines, which also give the derivatives used for the cross-partials. Best responses are computed on a grid of 2001 shares, and equilibria are the fixed points of the composed best responses, located on a grid of 401 rival strategies and refined by bisection. The unequal-budget grid uses $c_{11}=10$, $c_{01}=2$, $c_{00}/c_{11}\in\{1,1.7,3,5\}$, $w_0\in\{0.2,0.34,0.5\}$ and $\rho\in\{1.2,1.5,2,3\}$, excluding the symmetric network, with the budgets in \cref{sec:viralunequal}. Concavity is checked by second differences along the grid at 21 rival strategies. The spline cross-partials were checked at all 480 equilibria of this grid (including the 160 with equal budgets) against finite differences of the exact series, central where possible and one-sided of second order at the boundary, with steps $0.02T$ and $0.01T$: every sign agrees, and in the 320 unequal cases the median relative difference is 0.1\% (at most 7\%). Uniqueness was re-checked with a grid of 1{,}601 rival strategies (\texttt{spline\_fd\_check.py}). The code is \texttt{viral\_unequal.py}; the equal-budget grid is computed by the same code with $\sigma_A=\sigma_B$. The size of the transfer term of \cref{lem:Vsplit} at equilibrium is computed by \texttt{transfer\_size.py}.

\paragraph{Simulation of finite viral networks.} We checked the exact territory formula against simulated cascades on Poisson SBMs above the threshold. There were five two-community networks with $\rho\in\{1.5,2,3\}$ and $\lambda_2$ from 1.07 to 2.14, including one with weak cross links ($c_{01}=0.05$) where the tilt is large. We used $n\in\{10^4,3\times10^4,10^5,3\times10^5,10^6\}$, total seed densities $\varepsilon\in\{0.001,0.01,0.04,0.1\}$ and two seed directions, with 40 to 2{,}000 independent graphs per case. The simulation uses live-edge percolation and assigns each vertex to a uniformly chosen informer one layer closer to the seeds, which is the per-informer tie rule.
\begin{itemize}
\item For $n\ge10^5$ and $\varepsilon\ge0.01$, the simulated per-seed territories agree with the formula to within 0.65\% in every case, and are consistent with sampling error (the largest $|z|$ is 3.2 over 180 comparisons). Total reach agrees to within 0.15\% for every $n$.
\item The tilt is present in finite networks. In the network with weak cross links the lottery predicts $v_0/v_1=0.037$, while the formula gives 0.22--1.64 depending on the seeding, and the simulations at $n\ge3\times10^5$ agree with the formula to within 1\%.
\item Finite-$n$ error is visible only with few seeds: with $n=10^4$ and $\varepsilon=0.001$ (10 seeds) the error is 0.5--17\%, and it falls below 1\% by $n=10^5$ in all but one case.
\end{itemize}
The simulator was cross-checked against a direct implementation of the cascade on identical graphs. (Code: \texttt{fastsim.py}, \texttt{viral\_sbm\_check.py}.)

The code is available from the author on request.

\bibliographystyle{plainnat}
\bibliography{refs}
\end{document}